\documentclass[11pt]{amsart}
\usepackage{lipsum}
\makeatletter
\g@addto@macro{\endabstract}{\@setabstract}
\newcommand{\authorfootnotes}{\renewcommand\thefootnote{\@fnsymbol\c@footnote}}%
\makeatother

\usepackage{caption}
\usepackage[T1]{fontenc}
\usepackage{tipa}
\usepackage{enumitem}
\usepackage[dvipsnames]{xcolor}
\usepackage{setspace}
\usepackage[english]{babel}
\usepackage{amsmath,amsfonts,amssymb,amsthm,epsfig,epstopdf,url,array}
\usepackage[margin=1.4in]{geometry}
\usepackage{tikz-cd}
\usepackage{calc}
\usepackage{color,hyperref}
\usepackage[noabbrev]{cleveref}
\hypersetup{colorlinks}
\hypersetup{colorlinks={true},linkcolor={red},citecolor=green}
\usepackage{graphicx}
\usepackage{mathrsfs}
\graphicspath{{images/}}
\theoremstyle{plain}
\newtheorem{theorem}{Theorem}

\newtheorem{thm}{Theorem}[subsection]
\newtheorem{lem}[thm]{Lemma}
\newtheorem{prop}[thm]{Proposition}
\newtheorem{cor}[thm]{Corollary}

\theoremstyle{plain}
\newtheorem{defn}[thm]{Definition}

\theoremstyle{remark}
\newtheorem{rem}[thm]{Remark}

\newcommand{\mycomment}[1]{}
\usepackage{tikz}
\usepackage{mathtools}

\makeatletter
 \usepackage{longtable}
 \usepackage{tabularray}
\renewcommand{\tocsection}[3]{%
  \indentlabel{\@ifnotempty{#2}{\bfseries\ignorespaces#1 #2\quad}}\bfseries#3}
\renewcommand{\tocsubsection}[3]{%
  \indentlabel{\@ifnotempty{#2}{\ignorespaces#1 #2\quad}}#3}

\renewcommand{\tocsubsubsection}[3]{%
  \indentlabel{\@ifnotempty{#2}{\ignorespaces#1 #2\quad}}#3}

\newcommand\@dotsep{4.5}
\def\@tocline#1#2#3#4#5#6#7{\relax
  \ifnum #1>\c@tocdepth 
  \else
    \par \addpenalty\@secpenalty\addvspace{#2}%
    \begingroup \hyphenpenalty\@M
    \@ifempty{#4}{%
      \@tempdima\csname r@tocindent\number#1\endcsname\relax
    }{%
      \@tempdima#4\relax
    }%
    \parindent\z@ \leftskip#3\relax \advance\leftskip\@tempdima\relax
    \rightskip\@pnumwidth plus1em \parfillskip-\@pnumwidth
    #5\leavevmode\hskip-\@tempdima{#6}\nobreak
    \leaders\hbox{$\m@th\mkern \@dotsep mu\hbox{.}\mkern \@dotsep mu$}\hfill
    \nobreak
    \hbox to\@pnumwidth{\@tocpagenum{\ifnum#1=1\bfseries\fi#7}}\par
    \nobreak
    \endgroup
  \fi}
\AtBeginDocument{%
\expandafter\renewcommand\csname r@tocindent0\endcsname{0pt}
}
\def\l@subsection{\@tocline{2}{0pt}{2.5pc}{5pc}{}}
\makeatother

\usepackage{xcolor}
\usepackage[new]{old-arrows}
\usepackage{bm} 
\usepackage{multicol}
\usetikzlibrary{decorations.pathmorphing}
\DeclareMathOperator{\GL}{GL}

\usepackage{mathtools}

\DeclareMathOperator{\vol}{vol}

\newcommand\blfootnote[1]{%
  \begingroup
  \renewcommand\thefootnote{}\footnote{#1}%
  \addtocounter{footnote}{-1}%
  \endgroup
}

\date{} 

\begin{document}
\hypersetup{citecolor=blue}
\hypersetup{linkcolor=red}

\begin{center}
  \LARGE 
Explicit denominator bounds for primitive Beilinson-Flach Euler systems
  \normalsize
  \\
  \bigskip
  Alexandros Groutides \par 

  Instituto Matemáticas de la Universidad de Sevilla\par
\end{center}

\begin{abstract}
   Let $f_1$ and $f_2$ be $p$-ordinary newforms. Refining their imprimitive Beilinson-Flach Euler system using primitive Rankin-Selberg test data at the bad primes may introduce uniform $p$-adic denominators. We give explicit lower and upper bounds for the least possible denominator exponent arising in this primitive refinement. These bounds depend on the associated local representations. Our local analysis uses, as a starting point, the main integrality result of \cite{GroutidesRepresent.Theory} regarding $\GL(2)\times \GL(2)$ zeta integrals for ramified representations. We build on this by explicating the ideal they generate when evaluated on integral data.
\end{abstract}
\blfootnote{Work on this paper began while the author was funded by ERC101001051: Shimura varieties and the
Birch–Swinnerton-Dyer conjecture. 

This paper was completed while the author was funded by ATR$2024$-$154613$: La correspondencia de Langlands local y el dual unitario de los grupos $p$-ádicos clásicos.}
\vspace{-2em}
\section{Introduction}
Let $f_1$ and $f_2$ be $p$-ordinary newforms for an odd prime $p\geq 5$ that does not divide their levels. The Beilinson-Flach Euler system is a norm-compatible collection of Galois cohomology classes associated to the Rankin-Selberg convolution of $f_1$ and $f_2$, and it is key for establishing cases of the Bloch-Kato conjecture in analytic rank zero. It was constructed and studied in detail in the seminal work of Lei-Loeffler-Zerbes \cite{Lei_2014} (for weight-two forms) and Kings-Loeffler-Zerbes \cite{KLZreclaw} (for general weights). The explicit reciprocity law of \cite{KLZreclaw} relates the bottom class of this Euler system to Hida's imprimitive Rankin-Selberg $p$-adic $L$-function. Within its interpolation range, this $p$-adic $L$-function interpolates critical values of the Dirichlet $L$-series
\begin{align}\label{eq: L series}
    L_{(N_1N_2)}(\omega_1\omega_2,2s-2-k_1-k_2)\sum_{n\geq 1}a_n(f_1)a_n(f_2)n^{-s},
\end{align}
where $\omega_i, N_i\geq 5, k_i+2\geq 2, a_n(f_i)$ respectively denote the Nebentype, level, weight and $n$-th Fourier coefficient of $f_i$, and $L_{(N_1N_2)}(\omega_1\omega_2,s)$ denotes the Dirichlet $L$-function of $\omega_1\omega_2$ with its Euler factors at primes dividing $N_1N_2$ removed. The $L$-function \eqref{eq: L series} is often called \textit{imprimitive} since it differs, by finitely many Euler factors, from the \textit{primitive} $L$-function of $f_1$ and $f_2$ defined using the local Langlands correspondence for $\GL(2)$.

Refining the Beilinson-Flach Euler system to recover these missing primitive Euler factors requires a change of local test data at primes dividing $N_1N_2$. The resulting primitive Euler system is related to the Euler-corrected primitive Rankin-Selberg $p$-adic $L$-function which, within its interpolation region, interpolates critical values of the primitive $L$-function of $f_1$ and $f_2$. Although exact test data always exist, at least abstractly, over a field of coefficients, their compatibility with the integral structures underlying the Euler system is a separate question. The present paper gives explicit local obstructions and bounds for the smallest possible denominators arising in such a primitive refinement.

\subsection{Background and main results}\label{sec: background} Let $E$ be a large enough number field (see \Cref{sec:setup}) and let $\mathfrak{P}$ be a prime of $E$ above $p$ at which the newforms $f_i$ are ordinary. Write $\mathcal{O}_\mathfrak{P}$ for the ring of integers of $E_\mathfrak{P}$, $\varpi_\mathfrak{P}$ for a fixed uniformizer and $v_\mathfrak{P}$ for the valuation normalized by $v_\mathfrak{P}(\varpi_\mathfrak{P})=1$. We fix an isomorphism $\mathbf{C}\simeq\overline{\mathbf{Q}}_p$ extending the embedding $E\hookrightarrow \overline{\mathbf{Q}}_p$ determined by the choice $\mathfrak{P}|p$. 

Denote by $L^\mathrm{imp}(f_1\times f_2,s)$ the imprimitive $L$-function given in \eqref{eq: L series}.  It admits an Euler product decomposition $$
    L^\mathrm{imp}(f_1\times f_2,s)=\prod_\ell L^\mathrm{imp}_\ell(f_1\times f_2,s).$$
The primitive $L$-function is defined via the Euler product $$L^\mathrm{prim}(f_1\times f_2,s):=\prod_\ell L^\mathrm{prim}_\ell(f_1\times f_2,s),\ \ L^\mathrm{prim}_\ell(f_1\times f_2,s):=P_{f_1,f_2,\ell}^\mathrm{prim}(\ell^{-s})^{-1},$$
where $P_{f_1,f_2,\ell}^\mathrm{prim}(X)$ is the Artin local factor of the four-dimensional $E_\mathfrak{P}$-linear tensor product $G_\mathbf{Q}$-representation $V_\mathfrak{P}(f_1)\otimes_{E_\mathfrak{P}} V_\mathfrak{P}(f_2)$. We refer the reader to \Cref{sec: L functions} for a more precise definition. 

Let $S$ denote the set of prime divisors of $N:=N_1N_2$. We write $$S_{f_1,f_2}^\mathrm{bad}:=\{\ell\ \mathrm{prime}\  |\ L_\ell^\mathrm{imp}(f_1\times f_2,s)\neq L_\ell^\mathrm{prim}(f_1\times f_2,s) \},$$ and note that $S_{f_1,f_2}^\mathrm{bad}$ is a potentially proper subset of $S$. For every $\ell\in S_{f_1,f_2}^\mathrm{bad}$ we always have 
$$C_{f_1,f_2,\ell}(\ell^{-s}):=\frac{L_\ell^\mathrm{imp}(f_1\times f_2,s)}{L_\ell^\mathrm{prim}(f_1\times f_2,s)}\in \mathcal{O}_\mathfrak{P}[\ell^s,\ell ^{-s}],$$
and thus 
\begin{align}
    L^\mathrm{imp}(f_1\times f_2,s)=\left(\prod_{\ell\in S_{f_1,f_2}^\mathrm{bad}} C_{f_1,f_2,\ell}(\ell^{-s})\right) L^\mathrm{prim}(f_1\times f_2,s).
\end{align}
Our purpose is to quantify the cost, in powers of $\varpi_\mathfrak{P}$, of making the corresponding correction at the level of Beilinson-Flach Euler systems.

The existence of a primitive Euler system refinement with uniformly bounded denominators follows by replicating the argument of Loeffler-Zerbes \cite[\S $3.4$]{loeffler2025euleradjointmodularform}, given there for Asai-Flach Euler systems. One varies the test data at primes in $S$, chooses data representing the exact primitive local factors, and uses local multiplicity one to compare the resulting bottom class with the standard imprimitive one. We summarise this in \Cref{thm: into A} below. Let $T$ be the natural lattice in $(V_\mathfrak{P}(f_1)\otimes_{E_\mathfrak{P}} V_\mathfrak{P}(f_2))^*$ given by the image of integral \'etale cohomology (see \Cref{def: integral lattice}).

\begin{theorem}\emph{(\cite{Lei_2014}, \cite{KLZreclaw}, 
\cite{loeffler2025euleradjointmodularform})}\label{thm: into A} Let $c>0$ be an integer coprime to $6pN$ and let $\mathcal{R}$ be the set of square-free positive integers coprime to $cpN$. 
\begin{enumerate}
    \item[\textup{(A.1)}] There exists a family of ``imprimitive Beilinson-Flach elements'' 
    $$\left\{ _c\mathrm{BF}_{f_1,f_2,m}^\mathrm{imp}\in H^1_\mathrm{Iw}(\mathbf{Q}(\mu_{mp^\infty}),T)\right\}_{m\in\mathcal{R}}$$
satisfying the tame Euler system norm relations 
 \begin{align}\label{eq: intro Euler system norm relation}\mathrm{cores}^{m\ell}_m( _c\mathrm{BF}^\mathrm{imp}_{f_1,f_2,m\ell})=P_{f_1,f_2,\ell}(\ell^{-1}\sigma_\ell^{-1})\cdot\ _c\mathrm{BF}^\mathrm{imp}_{f_1,f_2,m},\end{align}
    where $\sigma_\ell$ denotes arithmetic Frobenius at $\ell$ as an element of $\mathrm{Gal}(\mathbf{Q}(\mu_{mp^\infty})/\mathbf{Q})$, and $P_{f_1,f_2,\ell}:=P_{f_1,f_2,\ell}^\mathrm{prim}=P_{f_1,f_2,\ell}^\mathrm{imp}$ for $\ell\nmid N.$
    \item[\textup{(A.2)}] Let $\delta_S^\mathrm{prim}=\otimes_{\ell\in S}\delta_\ell^\mathrm{prim}$ be a choice of exact Rankin-Selberg test data at every prime $\ell\in S$. There exists a family of ``primitive Beilinson-Flach elements'' 
$$\left\{_c\mathrm{BF}_{f_1,f_2,m}(\delta_S^\mathrm{prim})\in H^1_\mathrm{Iw}(\mathbf{Q}(\mu_{mp^\infty}),T)\right\}_{m\in\mathcal{R}}$$
satisfying the tame Euler system norm relations \eqref{eq: intro Euler system norm relation}, and an integer $t(\delta_S^\mathrm{prim})\geq 0$ only depending on $\delta_S^\mathrm{prim}$ such that 
\begin{align*}
    \varpi_\mathfrak{P}^{t(\delta_S^\mathrm{prim})}\cdot\ _c\mathrm{BF}^\mathrm{imp}_{f_1,f_2,1}= \left(\prod_{\ell\in S_{f_1,f_2}^\mathrm{bad}} C_{f_1,f_2,\ell}(\ell^{-1}\sigma_\ell^{-1})\right)\cdot\ _c\mathrm{BF}_{f_1,f_2,1}(\delta_S^\mathrm{prim}).
\end{align*}
\end{enumerate}
\end{theorem}

For each choice of exact test data $\delta_S^\mathrm{
prim}$, \Cref{thm: into A}(A.2) gives a uniform denominator, namely $\varpi_\mathfrak{P}^{t(\delta_S^\mathrm{
prim})}$, of the primitive Beilinson-Flach Euler system, but does not make it explicit. We refer the reader to \Cref{sec: denominators} for more details on how these denominators arise. 

Our main result below will give explicit lower and upper bounds for the least possible exponent $t(\delta_S^\mathrm{
prim})\in \mathbf{Z}_{\geq 0}$ arising in this refinement as one exhausts all possible choices of exact Rankin-Selberg test data $\delta_S^\mathrm{prim}$.

\subsubsection{Explicit denominator bounds} The denominator bounds will depend on the behavior of the local components of the $f_i$ at primes $\ell\in S_{f_1,f_2}^\mathrm{bad}$. To state our result, we introduce some more notation: 
\begin{itemize}
\item $\kappa:=\frac{1}{2}(k_1+k_2+2)\in\frac{1}{2}\mathbf{Z}_{\geq 2}$.
    \item $\pi_{f_i}\simeq\pi_{f_i,\infty}\otimes \otimes'_{\ell}\pi_{f_i,\ell}$ denotes the irreducible unitary automorphic representation of $\GL(2)$ associated to $f_i$.
    \item $\omega_{i,\ell}$ denotes the $\ell$-local component of the adelization of the Dirichlet character $\omega_i$, or equivalently the central character of $\pi_{f_i,\ell}.$ 
    \item If $\pi_1,\pi_2$ are smooth irreducible generic representations of $\ell$-adic $\GL(2)$,   $L(\pi_1\times\pi_2,s)$ denotes the associated Rankin-Selberg local $L$-factor defined using Jacquet's zeta integral (see \eqref{eq: zeta integral}). 
    \item If $\pi_i$ is a supercuspidal representation of $\ell$-adic $\GL(2)$, the integer $t_i:=t_{\pi_i}\in\{1,2\}$ is $1$ if $\pi_i$ is not isomorphic to its twist by the non-trivial unramified quadratic character, and $2$ otherwise.
    \item If $L(\pi_1\times\pi_2,s)$ is not identically equal to $1$ and the $\pi_i$ are non-supercuspidal, then it is of the form $\prod_{i=1}^d (1-a_i\ell^{-s})^{-1}$ with $d\in\{1,2,4\}$. In this case, we define the non-zero constant
   \begin{align*}\Delta(\pi_1,\pi_2):=\begin{dcases}
(\lambda-1),\ &\mathrm{if}\ d\in\{1\},\\
(\lambda-1)\prod_{\substack{1\leq i,j\leq d \\ i\neq j}}(\lambda a_i-a_j),\ &\begin{aligned}[c]\mathrm{if}\ d\in\{2,4\},\end{aligned}
\end{dcases}\end{align*}
where $\lambda\in\{\ell,\ell^2\}$ is $\ell$ if both $\pi_i$ are principal-series representations and $\ell^2$ otherwise.
\end{itemize}
\begin{theorem}\emph{(\Cref{thm: bounds})}\label{thm: intro bounds}
Assume that the $2$-adic local component of $f_i$ is dihedral if it's supercuspidal. The smallest possible $\mathfrak{P}$-adic denominator exponent $t_S^\mathrm{prim}\in \mathbf{Z}_{\geq 0}$ arising in a primitive Beilinson-Flach Euler system refinement of \emph{\Cref{thm: into A}(A.$2$)} satisfies
    $$\sum_{\ell\in S_{f_1,f_2}^\mathrm{bad}} t_\ell^{f_1,f_2}\leq t_S^\mathrm{prim}\leq \sum_{\ell\in S_{f_1,f_2}^\mathrm{bad}} T_\ell^{f_1,f_2},$$
    where for each $\ell\in S_{f_1,f_2}^\mathrm{bad}$, the constants $t_\ell^{f_1,f_2}, T_\ell^{f_1,f_2}\in \mathbf{Z}_{\geq 0}$ are defined as
    \begin{align*}
    t^{f_1,f_2}_\ell&:=\begin{dcases}
           \min\{v_\mathfrak{P}(\ell^{t_i}-1),v_\mathfrak{P}(C_{f_1,f_2,\ell}(\ell^{-\kappa}))\},\ &\begin{aligned}[c]
        \textup{if } \pi_{f_1,\ell},\pi_{f_2,\ell}\
        \textup{are supercuspidal},
      \end{aligned}\\[1ex]
           \min\{v_\mathfrak{P}(\ell-1),v_\mathfrak{P}(C_{f_1,f_2,\ell}(\ell^{-\kappa}))\},\ &\mathrm{otherwise},
       \end{dcases}
    \end{align*}
\begin{align*}
T_\ell^{f_1,f_2} &:=
\begin{dcases}
    v_{\mathfrak{P}}(\ell^{t_i}-1),
    & \begin{aligned}[c]
        \textup{if } \pi_{f_1,\ell},\pi_{f_2,\ell}\ 
        \textup{are supercuspidal},
      \end{aligned}\\[1ex]
    v_{\mathfrak{P}}(\ell-1),
    & \begin{aligned}[c]
        &\textup{if } \pi_{f_1,\ell},\pi_{f_2,\ell}
         \textup{ are both}\ \textup{half-ramified}\\
        &\textup{principal-series or unramified twists}\\
        &\textup{of the Steinberg representation},
      \end{aligned}\\[1ex]
    v_{\mathfrak{P}}\bigl(
      \Delta(\pi_{f_1,\ell},\pi_{f_2,\ell})\bigr),
    & \begin{aligned}[c]
        &\textup{if } \pi_{f_1,\ell},\pi_{f_2,\ell}\ 
        \textup{are not as above and}\\
        &\omega_{1,\ell}\omega_{2,\ell}\ \textup{is ramified},
      \end{aligned}\\[1ex]
      v_{\mathfrak{P}}\bigl((\ell-1)
      \Delta(\pi_{f_1,\ell},\pi_{f_2,\ell})\bigr),
    & \begin{aligned}[c]
        &\textup{otherwise}.
      \end{aligned}\\[1ex]
\end{dcases}
\end{align*}
\end{theorem}

The assumption that the $2$-adic local components are dihedral, if supercuspidal, is necessary to apply the local results of \cite{GroutidesRepresent.Theory} at $\ell=2$, but we expect that in both the present work and the work of \textit{op. cit.}, it can be removed. 

The question of bounding the minimal uniform denominator $\varpi_\mathfrak{P}^{t_S^\mathrm{prim}}$ becomes one of local representation theory: how much must exact local Rankin-Selberg test data be scaled ($\mathfrak{P}$-adically) to place them in the lattice that produces classes in the cohomology of the integral lattice $T$? We refer the reader to \Cref{sec: Euler systems} for more details on this.

\subsubsection{The local interpretation} One can formulate the local problem as follows. Let $F/\mathbf{Q}_\ell$ be a finite extension with ring of integers $\mathcal{O}$ and residue field cardinality $q$. Let $\pi_1,\pi_2$ be smooth irreducible generic tempered representations of $G:=\GL_2(F)$ with central characters $\omega_1,\omega_2$ respectively. Write $W_{\pi_i}^\mathrm{new}$ for the normalized Whittaker newform of $\pi_i$ realized in the appropriate Whittaker model. We set 
\begin{align}\label{eq: intro phi}
\Phi(\phi,g_1W_{\pi_1}^\mathrm{new},g_2W_{\pi_2}^\mathrm{new};q^s):=\frac{Z(\phi,g_1W_{\pi_1}^\mathrm{new},g_2W_{\pi_2}^\mathrm{new};s)}{L(\pi_1\times\pi_2,s)},\ \phi\in\mathcal{S}(F^2,\mathbf{C}), g_i\in G
\end{align}
where $Z(-;s)$ denotes the local Rankin-Selberg zeta integral \eqref{eq: zeta integral}. Jacquet's local theory shows that these normalized integrals are Laurent polynomials in $\mathbf{C}[q^s,q^{-s}]$ and span the unit ideal of $\mathbf{C}[q^s,q^{-s}]$. If the $\pi_i$ are local components of the newforms $f_i$, then the same is true with $\mathbf{C}$ replaced by the number field $E$ introduced at the beginning of \Cref{sec: background}. So taking $E$-valued Schwartz functions yields $E$-valued Laurent polynomials in \eqref{eq: intro phi}. An integral variant of this is a lot more subtle since the naive notion of integrality fails, i.e. taking $\mathcal{O}_E[1/q]$-valued $\phi$ does not yield $\mathcal{O}_E[1/q]$-valued Laurent polynomials in \eqref{eq: intro phi} regardless of how much the number field $E$ is enlarged. Our work in \cite{GroutidesRepresent.Theory} introduces the notion of $(\pi_1\times\pi_2)$-integral data (see \Cref{def: integrality}) and establishes the following integral refinement.
\begin{theorem}\emph{(\cite{GroutidesRepresent.Theory})}\label{thm: intro groutides}
    Let $\pi_1,\pi_2$ be smooth irreducible generic tempered representations of $G$ and assume that $\pi_i$ is dihedral if it's supercuspidal. Let $A=A_{\pi_1,\pi_2}\subseteq \mathbf{C}$ be a $\mathbf{Z}[\tfrac{1}{q},\mu_{\nu q^\tau}]$-algebra containing the spherical Hecke eigenvalues of $\pi_i$, if spherical, and/or the values of certain, at most four, unramified unitary characters of $F^\times$ determined by the $\pi_i$. For any $(\pi_1\times\pi_2)$-integral datum $(\phi,g_1,g_2)\in\mathcal{S}(F^2,A)\times G\times G$, we have  $$\Phi(\phi,g_1W_{\pi_1}^\mathrm{new},g_2W_{\pi_2}^\mathrm{new};q^s)\in A[q^s,q^{-s}]$$
    and the $A$-linear span of these normalized integrals is an ideal of $A[q^s,q^{-s}]$ which we call $I_A^\mathrm{new}(\pi_1,\pi_2).$
\end{theorem}

 Note that the dihedral assumption is always satisfied when $\ell\neq 2$. For a definition of the integers $\nu$ and $\tau$ we refer the reader to \textit{op. cit.} or to \eqref{eq: tau}. For a description of the unramified unitary characters determined by the $\pi_i$ mentioned in the above theorem, we refer the reader to \cite[Theorem $4.2.1$]{GroutidesRepresent.Theory}. In our global application to denominator bounds, the algebra $A$ is taken to be $E\cap \mathcal{O}_\mathfrak{P}$. Then, \Cref{thm: intro groutides} holds for $\pi_i=\pi_{f_i,\ell}$ for any $\ell\mid N$, and it is the local zeta integral analog of the fact that $(\pi_{f_1,\ell}\times \pi_{f_2,\ell})$-integral data for every $\ell\mid N$ are the ones producing classes in the cohomology of the integral lattice $T$.

\Cref{thm: intro groutides} is the starting point and the key ingredient in our local analysis. This is because bounding the ideal $I_A^\mathrm{new}(\pi_1,\pi_2)$ translates to bounding the $\mathfrak{P}$-adic denominator exponent of \Cref{thm: intro bounds}. Our local result below provides these local ideal bounds. In fact, in many cases we obtain an exact description of the ideal $I_A^\mathrm{new}(\pi_1,\pi_2)$.

\begin{theorem}\emph{(\Cref{thm: main local result})}\label{thm: intro D}
    Let $\pi_i,A,I_A^\mathrm{new}(\pi_1,\pi_2)$ be as in \emph{\Cref{thm: intro groutides}}. Moreover, set $C_{\pi_1,\pi_2}(q^{-s}):=L^\mathrm{imp}(\pi_1\times\pi_2,s)L(\pi_1\times\pi_2,s)^{-1}\in A[q^s,q^{-s}]$ with $L^\mathrm{imp}(\pi_1\times\pi_2,s)$ as in \emph{\Cref{def: imprimitv L factor}}. 
    
    If $L^\mathrm{imp}(\pi_1\times\pi_2,s)=L(\pi_1\times\pi_2,s)$,
$$I_A^\mathrm{new}(\pi_1,\pi_2)=A[q^s,q^{-s}].$$ 

 If $L^\mathrm{imp}(\pi_1\times\pi_2,s)\neq L(\pi_1\times\pi_2,s)$, the following are true:
\begin{enumerate}
    \item If $\pi_1,\pi_2$ are supercuspidal,
     $$I_A^\mathrm{new}(\pi_1,\pi_2)=\left\langle q^{t_{\pi_i}}-1,C_{\pi_1,\pi_2}(q^{-s})\right\rangle_{A[q^s,q^{-s}]}.$$
     \item If $\pi_1,\pi_2$ are both half-ramified principal-series or unramified twists of the Steinberg representation,
     $$I_A^\mathrm{new}(\pi_1,\pi_2)=\left\langle q-1,C_{\pi_1,\pi_2}(q^{-s}) \right\rangle_{A[q^s,q^{-s}]}.$$
     \item In all other cases, 
      \begin{align*}I_A^\mathrm{new}(\pi_1,\pi_2)\subseteq \left\langle q-1,C_{\pi_1,\pi_2}(q^{-s}) \right\rangle_{A[q^s,q^{-s}]},\end{align*} if $\omega_1\omega_2$ is ramified, 
        \begin{align*}\left\langle\Delta(\pi_1,\pi_2), L(\pi_1\times\pi_2,s)^{-1}\right\rangle_{A[q^s,q^{-s}]}\subseteq I_A^\mathrm{new}(\pi_1,\pi_2),\end{align*}
        and if $\omega_1\omega_2$ is unramified,
        \begin{align*}\left\langle (q-1)\Delta(\pi_1,\pi_2), L(\pi_1\times\pi_2,s)^{-1}\right\rangle_{A[q^s,q^{-s}]}\subseteq I_A^\mathrm{new}(\pi_1,\pi_2).\end{align*}
\end{enumerate}
\end{theorem}

All pairs of representations $(\pi_1,\pi_2)$ for which $L^\mathrm{imp}(\pi_1\times\pi_2,s)=L(\pi_1\times\pi_2,s)$ are tabulated in Table \ref{table: 2}. Similarly, all pairs of representations $(\pi_1,\pi_2)$ for which $L^\mathrm{imp}(\pi_1\times\pi_2,s)\neq L(\pi_1\times\pi_2,s)$ are tabulated in Table \ref{table: 3}.

\subsubsection{Proof strategy}

It should hopefully be apparent by now that \Cref{thm: intro bounds} can be obtained by applying the results of \Cref{thm: intro D} in the Beilinson-Flach primitive refinement of \Cref{thm: into A}. The lower bounds in \Cref{thm: intro bounds} are obtained by specializing, at each prime $\ell\mid N$, the ideal $I_A^\mathrm{new}(\pi_{f_1,\ell},\pi_{f_2,\ell})\big |_{s=0}$ and using the upper ideal bounds of \Cref{thm: intro D}. Conversely, the upper bounds in \Cref{thm: intro bounds} are obtained from the lower ideal bounds of \Cref{thm: intro D}, specifically the containment of explicit $A$-integral elements in $I_A^\mathrm{new}(\pi_{f_1,\ell},\pi_{f_2,\ell}).$ For more details on how \Cref{thm: intro D} gives rise to \Cref{thm: intro bounds}, we refer the reader to \Cref{sec: Euler systems}.

The proof of \Cref{thm: intro D} uses several local methods and makes up the bulk of this paper. We begin by classifying all pairs $(\pi_1,\pi_2)$ for which the standard integral datum is an exact test vector for the $L$-factor $L(\pi_1\times\pi_2,s)$, which amounts to classifying all pairs $(\pi_1,\pi_2)$ for which $L^\mathrm{imp}(\pi_1\times\pi_2,s)=L(\pi_1\times\pi_2,s).$

The next step is to show that for every pair with $L^\mathrm{imp}(\pi_1\times\pi_2,s)\neq L(\pi_1\times\pi_2,s)$ (i.e. every pair in Table \ref{table: 3}), the integral ideal $I_A^\mathrm{new}(\pi_1,\pi_2)$ is, in general, not as big as possible, i.e. not the whole of $A[q^s,q^{-s}].$ We partition the pairs of Table \ref{table: 3} into several pairwise disjoint families introduced at the beginning of \Cref{sec: non existence}, which we briefly recall here.
\begin{enumerate}
    \item[$\textbf{(P)}$]\label{item: P} At least one of the two representations is a ramified principal-series, but not both representations are half-ramified principal-series.
    \item[$\textbf{(H)}$]\label{item: H} Both representations are half-ramified principal-series.
    \item[$\textbf{(S)}$]\label{item: S} Both representations are twists of the Steinberg representation.
    \item[$\textbf{(C)}$]\label{item: C} Both representations are supercuspidal.
\end{enumerate}
In all cases, we use the full statement of \Cref{thm: intro groutides}. 

For pairs of type \hyperref[item: P]{(P)} and \hyperref[item: H]{(H)}, we make use of a fundamental identity from our earlier work in \cite{GroutidesRepresent.Theory} (see \eqref{eq: the reduction formula}), which relates $\Phi$ to a sum of auxiliary regularized integrals. We also use the fact that in both of these types of pairs, the poles of $L(\pi_1\times\pi_2,s)$ are generically regular. For type \hyperref[item: P]{(P)}, all poles of the $L$-factor appear as poles of the regularized integrals only in so-called ``non-boundary cases'' in the terminology of \cite{GroutidesRepresent.Theory}. We can then combine this crucial fact with an unramified family deformation of \eqref{eq: the reduction formula} to obtain upper ideal bounds. In type \hyperref[item: H]{(H)} poles also appear in ``boundary cases'', so our approach uses both a deformation-style argument as before, and an evaluation argument of the following form. Suppose that $(\phi,g_1,g_2)\in \mathcal{S}(F^2,A)\times G\times G$ is a $(\pi_1\times\pi_2)$-integral datum, and let $s_0\in\mathbf{C}$ be such that $q^{s_0}\in A^\times$. Because of \Cref{thm: intro groutides}, the difference 
$$\Phi(\phi,g_1W_{\pi_1}^\mathrm{new},g_2W_{\pi_2}^\mathrm{new};q^s)-\Phi(\phi,g_1W_{\pi_1}^\mathrm{new},g_2W_{\pi_2}^\mathrm{new};q^{s_0})\in (1-q^{s_0}q^{-s})A[q^s,q^{-s}].$$
By appropriately choosing $s_0$ and independently showing that $\Phi(\phi,g_1W_{\pi_1}^\mathrm{new},g_2W_{\pi_2}^\mathrm{new};q^{s_0})$ belongs in $(q-1)A$, we obtain an upper ideal bound of the required form. A similar evaluation argument is also used for other types of pairs. Regarding lower ideal bounds, for type \hyperref[item: H]{(H)} pairs they are essentially supplied by a result of Chen-Hsieh \cite{chen2020primitive}, and they exactly match our upper ideal bounds. For type \hyperref[item: P]{(P)} the situation is a lot more complicated. Our strategy relies on exhibiting a second explicit element in $I_A^\mathrm{new}(\pi_1,\pi_2)$ and then computing its resultant when paired against $L(\pi_1\times\pi_2,s)^{-1}$ which is easily seen to be an element of $I_A^\mathrm{new}(\pi_1,\pi_2)$. These resultants correspond to the constants $\Delta(\pi_1,\pi_2)$ in \Cref{thm: intro D}. Our approach to exhibiting this second element is further differentiated by whether $\omega_1\omega_2$ is ramified or unramified. This ramification, or lack thereof, affects the location and number of poles in the fundamental identity \eqref{eq: the reduction formula} mentioned before, and whether certain results of Kim \cite{kim2010test} can be applied or not.

For pairs of type \hyperref[item: S]{(S)} and \hyperref[item: C]{(C)} our approach needs to be altered since in this case $L(\pi_1\times\pi_2,s)$ always has exceptional poles, so regularized integrals do not suffice. However, we take advantage of the fact that for both such types the assumption that $L^\mathrm{imp}(\pi_1\times\pi_2,s)\neq L(\pi_1\times\pi_2,s)$ implies that $\pi_1$ is an unramified twist of $\pi_2^\vee$. In type-\hyperref[item: S]{(S)} we obtain upper ideal bounds using the standard unfolding of the local zeta integral, an evaluation argument of the form described above, and type \hyperref[item: S]{(S)}-specific results of \cite{GroutidesRepresent.Theory}. The approach for lower ideal bounds further depends on whether the representations are ramified \hyperref[item: S]{(rS)} or unramified \hyperref[item: S]{(uS)} twists of the Steinberg representation. In type \hyperref[item: S]{(rS)} we use the approach of type \hyperref[item: P]{(P)}, and in type \hyperref[item: S]{(uS)} we use a result of \cite{HsiehTripleproduct} which allows us to match our upper bounds. Finally, for type \hyperref[item: C]{(C)} upper and lower ideal bounds match and are obtained using the functional equation, an evaluation argument as before, and Bernstein's duality pairing.

\subsection{Acknowledgments}
I would like to thank David Loeffler for useful and motivating discussions during the very early stages of this project. I would also like to thank Robert Kurinczuk for pointing me to the PhD thesis of Kim \cite{kim2010test} which turned out to be useful. Finally, I would like to thank Alberto Mínguez for his help and support.

\subsection{AI disclosure}

All mathematical work and ideas are solely due to the author, who wrote this paper from scratch and takes full responsibility for its content. OpenAI’s GPT-6 assisted with literature searches, the typesetting of tables, and the correction of typos.  

{
  \hypersetup{linkcolor=black}
  \setcounter{tocdepth}{1}
  \tableofcontents
}
\section{Local preliminaries}
\subsection{Background}
Let $\ell$ be a prime number. Let $F/\mathbf{Q}_\ell$ be a finite extension with ring of integers $\mathcal{O}$, uniformizer $\varpi$, and residue field cardinality $q$. We write $v$ for the valuation normalized by $v(\varpi)=1$, and $|\cdot|$ for the associated absolute value. 

Let $G:=\GL_2(F)$, $B:=\left[\begin{smallmatrix}
    * & * \\
    & *
\end{smallmatrix}\right]$ the upper Borel subgroup, $P:=\left[\begin{smallmatrix}
    * & * \\
    & 1
\end{smallmatrix}\right]$ the upper mirabolic subgroup, $N:=\left[\begin{smallmatrix}
    1 & * \\
    & 1
\end{smallmatrix}\right]$ the upper unipotent radical, and $Z\simeq F^\times$ the center of $G$. Let  $K:=\GL_2(\mathcal{O})$ be the maximal open compact subgroup of $G$, and for $r\in \mathbf{Z}_{\geq 0},$ define the open compact subgroup 
$$K_r:=\left\{k\in K\ |\ k\equiv \left[\begin{smallmatrix}
    * & * \\
    0 & 1
\end{smallmatrix}
    \right]\mod\varpi^r
\right\}\subseteq K.$$
For a $\mathbf{Z}$-algebra $A\subseteq\mathbf{C}$ we write $\mathcal{S}(F^2,A)$ for the module of $A$-valued Schwartz functions on $F^2.$ We endow this with the structure of a smooth $A[G]$-module via the right translation action. 

Let $\psi:F\rightarrow \mathbf{C}^\times$ be an additive character of conductor $\mathcal{O}$, also regarded as a character of $N\simeq F$ in the natural way. Let $\pi_1,\pi_2$ be irreducible smooth generic representations of $G$ with central characters $\omega_1,\omega_2$ respectively. Throughout, if $\ell=2$, we implicitly assume that a supercuspidal representation is dihedral. We will only mention this again in the statements of main theorems. 

For smooth characters $\chi_1,\chi_2$ of $F^\times$ we write $c(\chi_i)$ for the conductor of $\chi_i$ and $I(\chi_1,\chi_2)$ for the usual normalized parabolic induction $\mathrm{ind}_{B}^G \left[\begin{smallmatrix}
    \chi_1 & \\
    & \chi_2
\end{smallmatrix}\right]$ which is irreducible if and only if $\chi_1\chi_2^{-1}\neq |\cdot|^{\pm 1}$. By a half-ramified (resp. fully-ramified) principal-series we mean a representation of the form $I(\chi_1,\chi_2)$ with exactly one ramified inducing character (resp. two). We write $\mathrm{St}$ for the Steinberg representation, i.e. the irreducible co-dimension-one subrepresentation of $I(|\cdot|^{1/2},|\cdot|^{-1/2})$. Finally, for a smooth character $\chi$ and a smooth representation $\pi$, we write $\chi\pi$ for the twist $\chi(\det(-))\otimes\pi.$ By an unramified (resp. ramified) twist of the Steinberg representation we mean a representation of the form $\chi\mathrm{St}$ with $\chi$ unramified (resp. ramified).

 Let $c(\pi_i)$ denote the conductor of $\pi_i$, and $$W_{\pi_1}^\mathrm{new}\in \mathcal{W}(\pi_1,\psi)^{K_{c(\pi_1)}},\ \ W_{\pi_2}^\mathrm{new}\in \mathcal{W}(\pi_2,\psi^{-1})^{K_{c(\pi_2)}}$$
be the unique, up to scalars, Whittaker newforms, normalized to take the value one at the identity. The existence and uniqueness of these distinguished vectors are due to Casselman \cite{casselman1973some}.
\begin{defn}
For elements $g_i\in G$, a Schwartz function $\phi\in\mathcal{S}(F^2,\mathbf{C})$, and a complex parameter $s\in\mathbf{C}$, the zeta integral of Jacquet-Langlands is defined as
\begin{align}\label{eq: zeta integral}
&Z(\phi,g_1W_{\pi_1}^\mathrm{new},g_2W_{\pi_2}^\mathrm{new};s):=\int_{N\backslash G} W_{\pi_1}^\mathrm{new}(gg_1)W_{\pi_2}^\mathrm{new}(gg_2)\phi((0,1)g)|\det(g)|^s\ dg\\
\nonumber&=\int_{K}\int_{(F^\times)^2}W_{\pi_1}^\mathrm{new}(\left[\begin{smallmatrix}
    y & \\
    & 1
\end{smallmatrix}\right]kg_1)W_{\pi_2}^\mathrm{new}(\left[\begin{smallmatrix}
    y & \\
    & 1
\end{smallmatrix}\right]kg_2)\phi((0,x)k)(\omega_1\omega_2)(x)|x|^{2s}|y|^{s-1}\ dk\ d^\times x\ d^\times y.
\end{align}
Here $dk$ is the Haar measure on $K$ giving it volume $1$, $d^\times x$ and $d^\times y$ are the Haar measures on $F^\times$ giving $\mathcal{O}^\times$ volume $1$, and $dg$ is the quotient measure on $N\backslash G$ uniquely determined by our normalizations of $dk,d^\times x,d^\times y$.
\end{defn}
We have the following celebrated result of Jacquet regarding the zeta integral introduced above.
\begin{thm}\emph{(\cite{automorphic_on_GL_II})}\label{thm: jacquet zeta integral}
    The zeta integral \eqref{eq: zeta integral} converges for $\Re(s)$ large enough and admits unique meromorphic continuation as a rational function in $\mathbf{C}(q^s).$ Moreover, there exists an $L$-factor $L(\pi_1\times\pi_2,s)$, only depending on the $\pi_i$, such that for any $(\phi,g_1,g_2)\in \mathcal{S}(F^2,\mathbf{C})\times G \times G$,
\begin{align*}\Phi(\phi,g_1W_{\pi_1}^\mathrm{new},g_2W_{\pi_2}^\mathrm{new};q^s):=\frac{Z(\phi,g_1W_{\pi_1}^\mathrm{new},g_2W_{\pi_2}^\mathrm{new};s)}{L(\pi_1\times\pi_2,s)}\end{align*}
is a Laurent polynomial in $\mathbf{C}[q^s,q^{-s}]$, and the $\mathbf{C}$-vector space given by 
\begin{align*}
    \mathrm{span}_\mathbf{C}\left\{\Phi(\phi,g_1W_{\pi_1}^\mathrm{new},g_2W_{\pi_2}^\mathrm{new};q^s)\ |\ (\phi,g_1,g_2)\in \mathcal{S}(F^2,\mathbf{C})\times G\times G\right\}
\end{align*}
is an ideal of $\mathbf{C}[q^s,q^{-s}]$ which contains $1$. 
\end{thm}

The zeta integral introduced above also satisfies a functional equation which we recall below. It will not be used until \Cref{sec: non existence}. We use the conventions of Jacquet-Piatetski-Shapiro-Shalika \cite{jacquet1983rankin}.
Let $W_1\in \mathcal{W}(\pi_1,\psi)$ and $W_2\in\mathcal{W}(\pi_2,\psi^{-1})$. Let $w:=\left[\begin{smallmatrix}
    & 1\\
    1&
\end{smallmatrix}\right]\in K$ and write $\widehat{W}_i$ for the Whittaker function $g\mapsto W_i(w\ ^tg^{-1})$. Then, $\widehat{W}_1\in\mathcal{W}(\pi_1^\vee,\psi^{-1})$ and $\widehat{W}_2\in \mathcal{W}(\pi_2^\vee,\psi)$. Moreover, for $\phi\in\mathcal{S}(F^2,\mathbf{C})$ we write $\widehat{\phi}(u,v):=\int_{F}\int_F\phi(x,y)\psi(ux+vy)\ dx\ dy$ for its Fourier transform where the additive measures $dx, dy$ are self-dual with respect to $\psi$.
\begin{thm}\emph{(\cite{jacquet1983rankin})}\label{thm: functional eq}
    We have the functional equation \begin{align} \frac{Z(\widehat{\phi},\widehat{W}_1,\widehat{W}_2;1-s)}{L(\pi_1^\vee\times\pi_2^\vee,1-s)}=\omega_2(-1)\varepsilon(\pi_1\times\pi_2,\psi,s) \frac{Z(\phi,W_1,W_2;s)}{L(\pi_1\times\pi_2,s)}
\end{align}
where $\varepsilon(\pi_1\times\pi_2,\psi,s)=\varepsilon(\pi_1\times\pi_2,\psi,1/2)q^{-a(\pi_1\times\pi_2)(s-1/2)}$ is an epsilon factor. Here $a(\pi_1\times\pi_2)\in\mathbf{Z}$ is the Rankin-Selberg conductor of the pair $(\pi_1,\pi_2)$.
\end{thm}
\subsection{Integrality}
In \cite{GroutidesRepresent.Theory}, we prove a certain integral refinement of \Cref{thm: jacquet zeta integral} for tempered representations. Before stating the main result of \textit{op. cit.} we recall some notation and definitions. We define constants
\begin{align}\label{eq: tau}\tau:=\tau(\pi_1,\pi_2):=\max\{c(\pi_1),c(\pi_2)\},\end{align}
$$\nu:=\nu(\pi_1,\pi_2):=\begin{dcases}
    1,\ &\mathrm{if\ }c(\pi_1)=c(\pi_2)=0, \\
    q^2-1,\ &\mathrm{if\ }c(\pi_1)+c(\pi_2)>0,\ \ell\neq 2, \\
    4(q^2-1),\ &\mathrm{if\ }c(\pi_1)+c(\pi_2)>0,\ \ell= 2.
\end{dcases}$$

For a subgroup $U\subseteq G$ and an element $g\in G$, we write $U^g:=g Ug^{-1}$.
\begin{defn}\label{def: integrality}
    Let $\pi_i$ be generic and tempered. Let $A=A_{\pi_1,\pi_2}\subseteq \mathbf{C}$ be a $\mathbf{Z}[\tfrac{1}{q},\mu_{\nu q^\tau}]$-algebra containing the spherical Hecke eigenvalues of $\pi_i$, if spherical, and/or the values of certain, at most four, unramified unitary characters of $F^\times$ determined by the $\pi_i$ as in \cite[Theorem $4.2.1$]{GroutidesRepresent.Theory}.
    
    A datum $(\phi,g_1,g_2)\in \mathcal{S}(F^2,A)\times G \times G$ is called $(\pi_1\times\pi_2)$-integral if $\phi$ is valued in the principal ideal $J_{(\phi,g_1,g_2)}\cdot A\subseteq A$ where
    $$J_{(\phi,g_1,g_2)}:=\frac{1}{\mathrm{vol}_{G}\left(\mathrm{Stab}_G(\phi)\cap K_{c(\pi_1)}^{g_1}\cap K_{c(\pi_2)}^{g_2}\right)}\in \mathbf{Z}_{\geq 1}$$
    and $\mathrm{vol}_G$ denotes the unramified Haar measure on $G$.
\end{defn}
\begin{thm}\emph{(\cite[Theorem $1.2.1$]{GroutidesRepresent.Theory})}\label{thm: integral GCD}
     Let $\pi_i$ be generic and tempered. If $\ell=2$, also assume that $\pi_i$ is dihedral if it's supercuspidal. Then, the $A$-module
  \begin{align*}
\mathrm{span}_A\Biggl\{
  \Phi(\phi,g_1W_{\pi_1}^{\mathrm{new}},
            g_2W_{\pi_2}^{\mathrm{new}};q^s)
  \ \Biggm|\
  \begin{gathered}
     (\phi,g_1,g_2)\in\mathcal{S}(F^2,A)\times G\times G\\
    (\pi_1\times\pi_2)\text{-}\mathrm{integral}
  \end{gathered}
\Biggr\}
\end{align*}
is contained in the $A$-integral Laurent polynomial ring $A[q^s,q^{-s}]$, and is an ideal of $A[q^s,q^{-s}]$. 
\end{thm}

In the following two sections we will investigate in more detail the precise structure of the $A[q^s,q^{-s}]$-ideal
\begin{align*}
I_A^\mathrm{new}&(\pi_1,\pi_2):=\\
&\mathrm{span}_A\Biggl\{
  \Phi(\phi,g_1W_{\pi_1}^{\mathrm{new}},
            g_2W_{\pi_2}^{\mathrm{new}};q^s)
  \ \Biggm|\
  \begin{gathered}
     (\phi,g_1,g_2)\in\mathcal{S}(F^2,A)\times G\times G\\
    (\pi_1\times\pi_2)\text{-}\mathrm{integral}
  \end{gathered}
\Biggr\}
\end{align*}
which shows up in \Cref{thm: integral GCD}. 

Our goals for the next couple of sections are as follows:
\begin{enumerate}
    \item Classify all pairs $(\pi_1,\pi_2)$ for which the equality $I_A^\mathrm{new}(\pi_1,\pi_2)=A[q^s,q^{-s}]$ holds. In other words, the exact $L$-factor $L(\pi_1\times\pi_2,s)$ can be represented as a finite linear combination of zeta integrals $Z(\phi,g_1W_{\pi_1}^\mathrm{new},g_2W_{\pi_2}^\mathrm{new};s)$ with each $(\phi,g_1,g_2)\in\mathcal{S}(F^2,A)\times G\times G$ being a $(\pi_1\times \pi_2)$-integral datum.
    \item If a pair $(\pi_1,\pi_2)$ satisfies $I_A^\mathrm{new}(\pi_1,\pi_2)\subsetneq A[q^s,q^{-s}]$, describe or bound this proper ideal $I_A^\mathrm{new}(\pi_1,\pi_2)$ explicitly.
\end{enumerate}
 
\section{Existence of $(\pi_1\times\pi_2)$-integral test vectors}\label{sec: existence}
 We start by noting the following. If $\pi_1,\pi_2$ are both unramified, then it is a well known fact that $$Z(\mathbf{1}_{\mathcal{O}^2},W_{\pi_1}^\mathrm{new}, W_{\pi_2}^\mathrm{new};s)=L(\pi_1\times \pi_2,s).$$
     Moreover, the datum $(\mathbf{1}_{\mathcal{O}^2},1,1)\in \mathcal{S}(F^2,A)\times G\times G$ is clearly $(\pi_1\times \pi_2)$-integral since $J_{(\mathbf{1}_{\mathcal{O}^2},1,1)}=1$. Thus, if both $\pi_1,\pi_2$ are unramified, $I_A^\mathrm{new}(\pi_1,\pi_2)=A[q^s,q^{-s}]$. Because of this, from now on we will implicitly assume that at least one of the $\pi_i$ is ramified, unless otherwise stated.
\subsection{A natural Schwartz function}
Let $\pi_1,\pi_2$ be irreducible smooth tempered representations of $G$. Write $\omega:=\omega_{1}\omega_2:F^\times\rightarrow\mathbf{C}^\times$. As in \eqref{eq: tau} we write $\tau:=\max\{c(\pi_1),c(\pi_2)\}\geq 1$. A natural Schwartz function to consider is 
\begin{align}\label{eq: Schwartz function}
    \phi_\tau:=\vol_G(K_\tau)^{-1}\cdot \mathbf{1}_{\varpi^\tau\mathcal{O}\times(1+\varpi^\tau\mathcal{O})}\in\mathcal{S}(F^2,A).
\end{align}
Then, since $\mathrm{Stab}_G(\phi_\tau)\cap K_{c(\pi_1)}\cap K_{c(\pi_2)}=K_\tau$, the datum $(\phi_\tau,1,1)$ is $(\pi_1\times\pi_2)$-integral.

In the rest of this section, we will classify and tabulate all pairs $(\pi_1,\pi_2)$ for which the $(\pi_1\times \pi_2)$-integral datum $(\phi_\tau,1,1)$ is a test vector, i.e. the equality $Z(\phi_\tau,W_{\pi_1}^\mathrm{new},W_{\pi_2}^\mathrm{new};s)=L(\pi_1\times \pi_2,s)$ is satisfied.

\begin{lem}\label{eq: lemma support of section}
    For any $s\in\mathbf{C}$, the well-defined function 
    \begin{align*}K&\rightarrow \mathbf{C}\\
    k&\mapsto\int_{F^\times}\phi_\tau((0,x)k)\omega(x)|x|^{2s}\ d^\times x,\end{align*}
    is supported on the mod-$\varpi^\tau$ Iwahori subgroup $I_\tau:=\left\{k\in K\ |\ k\equiv \left[\begin{smallmatrix}
    * & * \\
    0 & *
\end{smallmatrix}
    \right]\mod\varpi^\tau
\right\}$. It is completely determined by its value on central elements $\mathrm{diag}(u,u)$ with $u\in \mathcal{O}^\times/(1+\varpi^\tau \mathcal{O})$, which is $$\frac{\omega(u^{-1})\vol(1+\varpi^\tau\mathcal{O},d^\times x)}{\vol_G(K_\tau)}.$$
\begin{proof}
    This is standard and follows from a direct computation, using the definition of $\phi_\tau,$ the fact that $c(\omega)\leq\max\{c(\omega_{1}),c(\omega_{2})\}\leq \tau,$ and the decomposition
    $$I_\tau=\bigsqcup_{u\in \mathcal{O}^\times/(1+\varpi^\tau \mathcal{O})}\mathrm{diag}(u,u)K_\tau.$$
\end{proof}
\end{lem}
\subsection{Imprimitive $L$-factors}
\begin{defn}\label{def: imprimitv L factor}
    We define the imprimitive $L$-factor $L^\mathrm{imp}(\pi_1\times\pi_2,s)$ as
    $$L^\mathrm{imp}(\pi_1\times\pi_2,s):=\int_{F^\times} W_{\pi_1}^\mathrm{new}(\left[\begin{smallmatrix}
        y & \\
        & 1
    \end{smallmatrix}\right])W_{\pi_2}^\mathrm{new}(\left[\begin{smallmatrix}
        y & \\
        & 1
    \end{smallmatrix}\right])|y|^{s-1}\ d^\times y.$$
\end{defn}
\begin{rem}
    The fact that the integral above constitutes an ``$L$-factor'' follows from the simple description of the newform in the Kirillov model \cite[\S $2.4$]{schmidt2002some}. Moreover, we note that even if $L(\pi_1\times\pi_2,s)$ has no exceptional poles (i.e. $\pi_1$ is not an unramified twist of $\pi_2^\vee$), $L^\mathrm{imp}(\pi_1\times\pi_2,s)$ need not coincide with the regular $L$-factor $L_\mathrm{reg}(\pi_1\times\pi_2,s)$ which generates the $\mathbf{C}$-span of integrals $$\displaystyle\int_{F^\times}W_{\pi_1}^\mathrm{new}(\left[\begin{smallmatrix}
        y & \\
        & 1
    \end{smallmatrix}\right]g_1)W_{\pi_2}^\mathrm{new}(\left[\begin{smallmatrix}
        y & \\
        & 1
    \end{smallmatrix}\right]g_2)|y|^{s-1}\ d^\times y$$
    for varying $g_1,g_2\in G.$
\end{rem}
We tabulate $L^\mathrm{imp}(\pi_1\times\pi_2,s)$ in the following table using \cite[\S $2.4$]{schmidt2002some}, as we run through all possible pairs $(\pi_1,\pi_2)$ of irreducible smooth generic representations of $G$, excluding the case where $c(\pi_1)=c(\pi_2)=0.$

\begin{center}
\begin{talltblr}[
  caption = {Values of $L^\mathrm{imp}(\pi_1\times\pi_2,s)$},
  label = {table: 1},
  entry = none,
]{
  width = \linewidth,
  colspec = {
    Q[c,co=283,mode=math]
    Q[c,co=294,mode=math]
    Q[c,co=363,mode=math]
  },
  hlines,
  vlines,
  hline{2} = {2}{-}{},
  rulesep = 4pt,
}
\pi_1 & \pi_2 & L_{\mathrm{imp}}(\pi_1\times\pi_2,s) \\
\text{supercuspidal} & \text{any} & 1 \\
{\begin{gathered}
  \text{fully ramified}\\
  \text{principal series}
\end{gathered}} & \text{any} & 1 \\
{\begin{gathered}
  \text{ramified twist}\\
  \text{of Steinberg}
\end{gathered}} & \text{any} & 1 \\
{\begin{gathered}
  I(\chi_1,\chi_2),\\
  c(\chi_1)>0,c(\chi_2)=0
\end{gathered}}
&
{\begin{gathered}
  I(\mu_1,\mu_2),\\
  c(\mu_1)c(\mu_2)=0
\end{gathered}}
&
{\begin{gathered}
  L(\chi_2\mu_1,s)
  \cdot L(\chi_2\mu_2,s)
\end{gathered}} \\
{\begin{gathered}
  I(\chi_1,\chi_2),\\
  c(\chi_1)>0,\;c(\chi_2)=0
\end{gathered}}
&
\chi\mathrm{St},\;c(\chi)=0
&
L(\chi_2\chi\lvert\cdot\rvert^{1/2},s) \\
\chi\mathrm{St},\;c(\chi)=0
&
\mu\mathrm{St},\;c(\mu)=0
&
L(\chi\mu\lvert\cdot\rvert,s) \\
\chi\mathrm{St},\;c(\chi)=0
&
{\begin{gathered}
  I(\mu_1,\mu_2),\\
  c(\mu_1)=c(\mu_2)=0
\end{gathered}}
&
{\begin{gathered}
  L(\chi\lvert\cdot\rvert^{1/2}\mu_1,s)
  \cdot L(\chi\lvert\cdot\rvert^{1/2}\mu_2,s)
\end{gathered}} \\
\end{talltblr}
\end{center}
\begin{prop}\label{prop: natural datum}
    The datum $(\phi_\tau,1,1)$ is an exact test vector if and only if $L(\pi_1\times\pi_2,s)=L^\mathrm{imp}(\pi_1\times \pi_2,s)$. Equivalently, this holds if and only if the pair $(\pi_1,\pi_2)$ can be found in the following table, up to interchanging $\pi_1$ with $\pi_2$.
    \renewcommand{\tablename}{\textup{Table}}
    \begin{longtblr}[
  caption = {\emph{Pairs with }$L^\mathrm{imp}(\pi_1\times\pi_2,s)=L(\pi_1\times\pi_2,s)$}\label{table: 2} ,
  entry = none,
]{
  width = \linewidth,
  colspec = {
    Q[c,co=283,mode=math]
    Q[c,co=294,mode=math]
    Q[c,co=363,mode=math]
  },
  hlines,
  vlines,
  hline{2} = {2}{-}{},
rulesep = 4pt,
}
\pi_1 & \pi_2 & \mathrm{additional\ conditions} \\
{\begin{gathered}
  \mathrm{unramified}
\end{gathered}} & \mathrm{ramified} & - \\
\mathrm{supercuspidal} & \mathrm{ramified} & \pi_1\not\simeq |\cdot|^{s_0}\pi_2^\vee \\
{\begin{gathered}
  \chi\mathrm{St}
\end{gathered}} & \mu\mathrm{St} & c(\chi\mu)>0 \\
{\begin{gathered}
  \chi\mathrm{St}
\end{gathered}}
&
{\begin{gathered}
  I(\mu_1,\mu_2),\\
  c(\pi_2)>0
\end{gathered}}
&
{\begin{gathered}
 c(\chi\mu_i)>0,\\
 \mathrm{if}\ c(\chi)c(\mu_i)> 0
\end{gathered}} \\
{\begin{gathered}
  I(\chi_1,\chi_2),\\
  c(\pi_1)>0
\end{gathered}}
&
{\begin{gathered}
  I(\mu_1,\mu_2),\\
  c(\pi_2)>0
\end{gathered}}
&
{\begin{gathered}
  c(\chi_i\mu_j)>0,\\
  \mathrm{if}\ c(\chi_i)c(\mu_j)> 0
\end{gathered}} \\

\end{longtblr}
\begin{proof}
  We have
   \begin{align*}
       Z(\phi_\tau,W_{\pi_1}^\mathrm{new},W_{\pi_2}^\mathrm{new};s)=\\
       \vol_G(K_\tau)\sum_{k\in K/K_\tau}&\int_{F^\times}W_{\pi_1}^\mathrm{new}(\left[\begin{smallmatrix}
           y & \\
           & 1
       \end{smallmatrix}\right]k)W_{\pi_2}^\mathrm{new}(\left[\begin{smallmatrix}
           y & \\
           & 1
       \end{smallmatrix}\right]k)|y|^{s-1}\ d^\times y\\
       &\times\int_{F^\times }\phi_\tau((0,x)k)\omega(x)|x|^{2s}\ d^\times x.
   \end{align*}
   Then, using \Cref{eq: lemma support of section}, and the decomposition $$I_\tau=\bigsqcup_{u\in \mathcal{O}^\times/(1+\varpi^\tau \mathcal{O})}\mathrm{diag}(u,u)K_\tau,$$
   we get that
   \begin{align*}
       Z(&\phi_\tau,W_{\pi_1}^\mathrm{new},W_{\pi_2}^\mathrm{new};s)=\\
       &\vol(1+\varpi^\tau\mathcal{O},d^\times x)\sum_{u\in \mathcal{O}^\times/(1+\varpi^\tau \mathcal{O})}\omega(u^{-1})\int_{F^\times} W_{\pi_1}^\mathrm{new}(\left[\begin{smallmatrix}
           yu & \\
           & u
       \end{smallmatrix}\right])W_{\pi_2}^\mathrm{new}(\left[\begin{smallmatrix}
           yu & \\
           & u
       \end{smallmatrix}\right])|y|^{s-1}\ d^\times y\\
       &=\int_{F^\times} W_{\pi_1}^\mathrm{new}(\left[\begin{smallmatrix}
           y & \\
           & 1
       \end{smallmatrix}\right])W_{\pi_2}^\mathrm{new}(\left[\begin{smallmatrix}
           y & \\
           & 1
       \end{smallmatrix}\right])|y|^{s-1}\ d^\times y\\
       &=L^\mathrm{imp}(\pi_1\times \pi_2,s)
   \end{align*}
   as required. The equivalent formulation in terms of Table \ref{table: 2} follows by comparing Table \ref{table: 1} with the explicit description of $L(\pi_1\times\pi_2,s)$ due to \cite{automorphic_on_GL_II} and \cite{gelbart1976relation} (\textit{cf.} \cite[\S $2.4$]{GroutidesRepresent.Theory}).
\end{proof}
\end{prop}
\begin{cor}
    Suppose that the pair $(\pi_1,\pi_2)$ satisfies $L(\pi_1\times\pi_2,s)=L_\mathrm
    {imp}(\pi_1\times \pi_2,s)$, or equivalently, it is among the pairs present in Table \ref{table: 2}. Then,
    $$I_A^\mathrm{new}(\pi_1,\pi_2)=A[q^s,q^{-s}].$$
    \begin{proof}
        The inclusion $I_A^\mathrm{new}(\pi_1,\pi_2)\subseteq A[q^s,q^{-s}]$ is part of \Cref{thm: integral GCD}. Equality follows from \Cref{prop: natural datum} and the fact that the datum $(\phi_\tau,1,1)$ is $(\pi_1\times\pi_2)$-integral.
    \end{proof}
\end{cor}

Following the above corollary, we now list all remaining pairs $(\pi_1,\pi_2)$, up to interchanging $\pi_1$ with $\pi_2$, for which we still need to determine whether $I_A^\mathrm{new}(\pi_1,\pi_2)$ is as large as possible or whether there is a genuine obstruction. 
 \par\noindent
\begin{talltblr}[
  caption = {Pairs with
    $L^\mathrm{imp}(\pi_1\times\pi_2,s)
    \neq L(\pi_1\times\pi_2,s)$},
  label = {table: 3},
  entry = none,
]{
  width = \linewidth,
  colspec = {
    Q[c,co=283,mode=math]
    Q[c,co=294,mode=math]
    Q[c,co=363,mode=math]
  },
  hlines,
  vlines,
  hline{2} = {2}{-}{},
rulesep = 4pt,
}
\pi_1 & \pi_2 & \mathrm{additional\ conditions} \\
{\begin{gathered}
  \mathrm{supercuspidal}
\end{gathered}} & \mathrm{supercuspidal} & \pi_1\simeq |\cdot|^{s_0}\pi_2^\vee \\
{\begin{gathered}
  \chi\mathrm{St}
\end{gathered}} & \mu\mathrm{St} & c(\chi\mu)=0 \\
{\begin{gathered}
  \chi\mathrm{St},\\
  c(\chi)>0
\end{gathered}}
&
{\begin{gathered}
  I(\mu_1,\mu_2),\\
  c(\pi_2)>0
\end{gathered}}
&
{\begin{gathered}
 c(\chi\mu_i)=0,\\
 \mathrm{for\ some\ }i\in\{1,2\}\\ \mathrm{with}\ c(\mu_i)> 0
\end{gathered}} \\
{\begin{gathered}
  I(\chi_1,\chi_2),\\
  c(\pi_1)>0
\end{gathered}}
&
{\begin{gathered}
  I(\mu_1,\mu_2),\\
  c(\pi_2)>0
\end{gathered}}
&
{\begin{gathered}
  c(\chi_i\mu_j)=0,\\ \mathrm{for\ some\ } i,j\in\{1,2\}\\ \mathrm{with}\ c(\chi_i)c(\mu_j)>0 
\end{gathered}} \\

\end{talltblr}
\par

\section{Obstructions to $(\pi_1\times\pi_2)$-integral test vectors}\label{sec: non existence}

The goal of this section is to show that for all remaining pairs in Table \ref{table: 3}, the integral ideal $I_{A}^\mathrm{new}(\pi_1,\pi_2)$ is, in general, \textit{not} as big as possible. We will show, among other things, that for all pairs in Table \ref{table: 3}, 
\begin{align}\label{eq: what we ar eproving in non existence}
    I_A^\mathrm{new}(\pi_1,\pi_2)\subseteq \left\langle q-1, Q_{\pi_1,\pi_2}(q^s) \right\rangle_{A[q^s,q^{-s}]}
\end{align}
where $Q_{\pi_1,\pi_2}(q^s)^{-1}$ is either $L(\pi_1\times\pi_2,s)$, or a certain unramified $\GL(1)$ $L$-factor appearing in $L(\pi_1\times\pi_2,s).$ Our proof for the remaining pairs in Table \ref{table: 3} will be (re)organized in four cases which are essentially differentiated by the behavior of the poles of $L_\mathrm{reg}(\pi_1\times\pi_2,s)$. The four disjoint cases are as follows:
\begin{enumerate}
    \item[$\textbf{(P)}$] At least one of the two representations is a ramified principal-series representation, but not both representations are half-ramified principal-series representations. This case fully covers the third row of Table \ref{table: 3} and most of the fourth row of Table \ref{table: 3}. If both representations are principal-series we further abbreviate this by \textbf{(PP)}. If one of them is a Steinberg representation we instead abbreviate this by \textbf{(PS)}.
    \item[$\textbf{(H)}$] Both representations are half-ramified principal-series representations. This case covers the remaining cases in the fourth row of Table \ref{table: 3}. 
    \item[$\textbf{(S)}$] Both representations are twists of the Steinberg representation. This case fully covers the second row of Table \ref{table: 3}. If the twisting characters are unramified we further abbreviate this type by \textbf{(uS)}. If the twisting characters are ramified we instead abbreviate this type by \textbf{(rS)}.
    \item[$\textbf{(C)}$] Both representations are supercuspidal. This case fully covers the first row of Table \ref{table: 3}. 
\end{enumerate}

We will use these abbreviations from this point onward.
\subsubsection{Unramified twists}
Before we begin proving this, we briefly remark that it suffices to prove \eqref{eq: what we ar eproving in non existence} up to unramified twists. More precisely, for a pair $(\pi_1,\pi_2)$, and for $A$-valued unitary unramified characters $\chi,\mu$ of $F^\times$, \eqref{eq: what we ar eproving in non existence} holds for $(\pi_1,\pi_2)$ if and only if it holds for $(\chi^{-1}\pi_1,\mu^{-1}\pi_2).$ To see this, first note that the conductor of $\pi_i$ remains unchanged after an unramified twist. Hence $(\pi_1\times\pi_2)$-integral data coincide with $(\chi^{-1}\pi_1\times\mu^{-1}\pi_2)$-integral data. Now, write $\chi\mu=|\cdot|^{s_0}$ for some $s_0\in\mathbf{C}$. Then, the map $i_{s_0}:A[q^{s},q^{-s}]\rightarrow A[q^{s},q^{-s}], q^s\mapsto q^{s_0}q^s$ is an $A$-algebra isomorphism since $q^{s_0}\in A^\times$. One easily checks that 
\begin{align*}\Phi(\phi,g_1W_{\pi_1}^\mathrm{new},&g_2W_{\pi_2}^\mathrm{new};q^s)\\
&=\chi(\det(g_1))\mu(\det(g_2))\Phi(\phi,g_1W_{\chi^{-1}\pi_1}^\mathrm{new},g_2W_{\mu^{-1}\pi_2}^\mathrm{new};q^{s+s_0})\\
&=\underbrace{\chi(\det(g_1))\mu(\det(g_2))}_{\in A^\times}i_{s_0}(\Phi(\phi,g_1W_{\chi^{-1}\pi_1}^\mathrm{new},g_2W_{\mu^{-1}\pi_2}^\mathrm{new};q^{s})),\end{align*}
and hence $I_A^\mathrm{new}(\pi_1,\pi_2)=i_{s_0}(I_A^\mathrm{new}(\chi^{-1}\pi_1,\mu^{-1}\pi_2))$.
But then, our remark follows by the compatibility of $L$-factors with unramified twists and the defining property of $Q_{\pi_1,\pi_2}(q^s).$
\subsection{Type (P) pairs}\label{sec: ps deformations}
Throughout this section we will always assume that $\pi_2=I(\mu_1,\mu_2)$ is a tempered ramified principal-series representation. Up to unramified twisting we may assume that $\pi_2=I(\mu_1\mu,\mu_2\mu^{-1})$ with $\mu$ unramified, $\mu_1$ ramified, $\mu_2$ either ramified or trivial, and $\mu_i(\varpi)=1$. Since $\pi_2$ is a principal-series representation, of the remaining cases of Table \ref{table: 3}, we are in the bottom two rows. Thus, $\pi_1$ is either a ramified principal-series or a ramified twist of the Steinberg representation. Moreover, in all cases, the $L$-factor $L(\pi_1\times\pi_2,s)$ is not identically equal to $1.$ For this section, it will be convenient to introduce the notation $P_{\pi_1,\pi_2}(q^s):=L(\pi_1\times\pi_2,s)^{-1}\in A[q^s,q^{-s}]$. In this section, for reasons stated in \Cref{rem: hr x hr}, we will exclude the case where \textit{both} $\pi_1$ and $\pi_2$ are half-ramified.

For any $(\pi_1\times\pi_2)$-integral datum $(\phi,g_1,g_2)$, \cite[\S $3$]{GroutidesRepresent.Theory} gives 
       \begin{equation}\label{eq: the reduction formula}
           (1-q^{-2s})\Phi(\phi,g_1 W_{\pi_1}^\mathrm{new},g_2 W_{\pi_2}^\mathrm{new};q^s)=P_{\pi_1,\pi_2}(q^s)\sum_\gamma n_\gamma V_\gamma q^{-m_\gamma s} \mathcal{I}_{\pi_1\times\pi_2}^\mathrm{new} (\gamma;s)
       \end{equation}
       where $\gamma=(\gamma_1,\gamma_2)$ runs over a finite subset of $P_\mathrm{diag}\backslash (G\times G)/(K_{c(\pi_1)}\times K_{c(\pi_2)})$, $n_\gamma\in A$, $m_\gamma\in \mathbf{Z}$, $V_\gamma$ is a certain inverse volume factor with respect to a normalized Haar measure on $P$ (see \cite[\S $3(12)$]{GroutidesRepresent.Theory}), and $\mathcal{I}_{\pi_1\times\pi_2}^\mathrm{new}$ is the regularized integral
       \begin{align*}
           \mathcal{I}_{\pi_1\times\pi_2}^\mathrm{new}(\gamma;s):=\int_{F^\times}W_{\pi_1}^\mathrm{new}(\left[\begin{smallmatrix}
        y & \\
        & 1
    \end{smallmatrix}\right]\gamma_1)W_{\pi_2}^\mathrm{new}(\left[\begin{smallmatrix}
        y & \\
        & 1
    \end{smallmatrix}\right]\gamma_2)|y|^{s-1}\ d^\times y.
       \end{align*}
       In \textit{op. cit.}, the sum on the right hand side of \eqref{eq: the reduction formula} is analyzed using certain double coset representatives, for $P_\mathrm{diag}\backslash(G\times G)/(K_{c(\pi_1)}\times K_{c(\pi_2)})$, constructed from \cite[Lemma $2.13$]{Saha_2015} (cf. \cite[Lemma $4.0.2$]{GroutidesRepresent.Theory}). These coset representatives are of the form $\gamma=(z_1 g_{t_1,k_1,v_1},z_2 n g_{t_2,k_2,v_2})$ where $z_i\in Z$, $n\in N$, and the elements $g_{t_i,k_i,v_i}\in G$ are indexed by $t_i\in\mathbf{Z},k_i\in\{0,\dots, c(\pi_i)\},$ and $v_i\in\mathcal{O}^\times$. Their exact definition is not important for the current purposes, so we refer the reader to \textit{op. cit.} for further details.

    Then, by \cite[\S $4$]{GroutidesRepresent.Theory}, the right-hand side of \eqref{eq: the reduction formula} is always of the form $$a_{\pi_1,\pi_2}(q^s)P_{\pi_1,\pi_2}(q^s)+(q-1)b_{\pi_1,\pi_2}(q^s)$$
        for Laurent polynomials in one variable $a_{\pi_1,\pi_2}(q^s),b_{\pi_1,\pi_2}(q^s)\in A[q^s,q^{-s}].$ Thus,
\begin{align}\label{eq: Laurent polys over A}
    (1-q^{-2s})\Phi(\phi,g_1 W_{\pi_1}^\mathrm{new},&g_2 W_{\pi_2}^\mathrm{new};q^s)=\\
     \nonumber      &P_{\pi_1,\pi_2}(q^s)a_{\pi_1,\pi_2}(q^s)+(q-1)b_{\pi_1,\pi_2}(q^s)
\end{align}
as Laurent polynomials in $A[q^s,q^{-s}]$. So the Laurent polynomial in question, namely $\Phi(\phi,g_1 W_{\pi_1}^\mathrm{new},g_2 W_{\pi_2}^\mathrm{new};q^s)$, is an element of the ideal $\left\langle q-1, P_{\pi_1,\pi_2}(q^s)\right\rangle_{A[q^s,q^{-s}]}$, \textit{after} multiplying by $1-q^{-2s}$. We will now show that for $\pi_1,\pi_2$ as above, multiplication by $1-q^{-2s}$ is not necessary. The way we do it is by first deforming \eqref{eq: Laurent polys over A} and placing it inside an algebraic family. There, we can formally show that the extra factor of $1-q^{-2s}$ is redundant. Then, and only then, we specialize back to the original setting.
\begin{rem}\label{rem: hr x hr}
    Before proceeding with the deformation argument, we remark that the right-hand side of \eqref{eq: Laurent polys over A} is \textit{not} of this form when both $\pi_1$ and $\pi_2$ are half-ramified principal-series representations. This is because, in this case, the integrals $\mathcal{I}_{\pi_1\times\pi_2}^\mathrm{new}(\gamma;s)$ give rise to poles in the so-called ``boundary cases'' in the terminology of \cite[\S $6$]{GroutidesRepresent.Theory}. Thus, this case will be dealt with separately in the next section. 
\end{rem}
\subsubsection{The deformation parameter}
For $u\in S^1:=\{u\in \mathbf{C}\ |\ |u|=1\}$, define the unramified unitary character $\chi_u:F^\times\rightarrow\mathbf{C}^\times$ by $\chi_u(\varpi):=u.$ Then, we define $$\pi_2(u):=I(\mu_1\mu\chi_u,\mu_2\mu^{-1}\chi_u^{-1}).$$
The representation $\pi_2(u)$ is still tempered, and it has the same conductor and central character as $\pi_2$. Thus, for any irreducible smooth representation $\pi_1$, every $(\pi_1\times\pi_2)$-integral datum $(\phi,g_1,g_2)\in\mathcal{S}(F^2,A)\times G\times G$ can be regarded as a $(\pi_1\times \pi_2(u))$-integral datum in $\mathcal{S}(F^2,A[u,u^{-1}])\times G\times G$. Moreover, $P_{\pi_1,\pi_2(u)}(q^s)=P_{\pi_1,\pi_2}(u,q^s)$ for a two-variable Laurent polynomial $P_{\pi_1,\pi_2}(T,q^s)\in A[T,T^{-1},q^s,q^{-s}]$, which specializes to $P_{\pi_1,\pi_2}(1,q^s)=P_{\pi_1,\pi_2}(q^s).$ Regarding $(\phi,g_1,g_2)$ as a $(\pi_1\times\pi_2(u))$-integral datum we obtain
       \begin{align}\label{eq: reduction family}
           (1-q^{-2s})\Phi(\phi,g_1 W_{\pi_1}^\mathrm{new},g_2 W_{\pi_2(u)}^\mathrm{new};q^s)=P_{\pi_1,\pi_2}(u,q^s)\sum_\gamma n_\gamma V_\gamma q^{-m_\gamma s} \mathcal{I}_{\pi_1\times\pi_2(u)}^\mathrm{new} (\gamma;s),
       \end{align}
       and specializing this at $u=1$ recovers \eqref{eq: the reduction formula}. Moreover, looking at the formulas of Assing \cite[Lemma $3.4$, Lemma $3.5$ \& Lemma $3.6$]{Assing_2018}, we see that the deformation parameter $u$ appears on the right-hand side of \eqref{eq: reduction family} only through monomials of the form $u$ and $u^{-1}$. This, combined with the integrality results of \cite{GroutidesRepresent.Theory}, implies that we have an equality of elements in $A[u,u^{-1}][q^s,q^{-s}]$
       \begin{align}\label{eq: to put in family}
           (1-q^{-2s})\Phi(\phi,g_1 W_{\pi_1}^\mathrm{new},&g_2 W_{\pi_2(u)}^\mathrm{new};q^s)=\\
     \nonumber      &P_{\pi_1,\pi_2}(u,q^s)a_{\pi_1,\pi_2}(u;q^s)+(q-1)b_{\pi_1,\pi_2}(u;q^s)
       \end{align}
    for Laurent polynomials $a_{\pi_1,\pi_2}(T,q^s),b_{\pi_1,\pi_2}(T,q^s)\in A[T,T^{-1},q^s,q^{-s}].$
\subsubsection{A universal family}

Now, let $T$ be an indeterminate and define the unramified character $\chi_T:F^\times\rightarrow\mathbf{C}(T)^\times, \varpi\mapsto T.$ Consider the irreducible $\mathbf{C}(T)$-valued principal-series representation $$\pi_2(T):=I(\mu_1\mu\chi_T,\mu_2\mu^{-1}\chi_T^{-1}).$$
Let $W_{\pi_2(T)}^\mathrm{new}\in\mathcal{W}(\pi_2(T),\psi^{-1})$ denote the unique Whittaker newform normalized to take the value one at the identity. It follows from \cite[$(20)$ \& $(27)$]{schmidt2002some} and compatibility of $\GL(1)$-epsilon-factors with unramified twists that $W_{\pi_2(T)}^\mathrm{new}(g)\in \mathbf{C}[T,T^{-1}]$ for all $g\in G.$ Moreover, specializing $W_{\pi_2(T)}^\mathrm{new}$ at $T=u\in S^1$ recovers the normalized Whittaker newvector in $\mathcal{W}(\pi_2(u),\psi^{-1}).$

Now we use a special case (i.e. $n=2$) of the theory of Rankin-Selberg zeta integrals in families, developed in \cite[\S $3$]{kurinczuk2017rankin}: For any $(\phi,g_1,g_2)\in \mathcal{S}(F^2,\mathbf{C})\times G\times G$, we obtain a formal zeta-integral $Z(\phi,g_1W_{\pi_1}^\mathrm{new},g_2W_{\pi_2(T)}^\mathrm{new};q^s)$ which is, a priori, an element of $\mathbf{C}[T,T^{-1}](q^s)$, but is actually shown, by \textit{op. cit.}, to satisfy 
\begin{align}
Z(\phi,g_1W_{\pi_1}^\mathrm{new},g_2W_{\pi_2(T)}^\mathrm{new};q^s)= P_{\pi_1,\pi_2}(T,q^s)^{-1}\cdot \Phi(\phi, g_1W_{\pi_1}^\mathrm{new}, g_2 W_{\pi_2(T)}^\mathrm{new};q^s)
\end{align}
for a Laurent polynomial $\Phi(\phi, g_1W_{\pi_1}^\mathrm{new}, g_2 W_{\pi_2(T)}^\mathrm{new};q^s)\in \mathbf{C}[T,T^{-1},q^s,q^{-s}]$, which specializes at $T=u\in S^1$ to the $\Phi(\phi,g_1W_{\pi_1}^\mathrm{new},g_2W_{\pi_2(u)}^\mathrm{new};q^s)\in \mathbf{C}[q^s,q^{-s}]$ of \eqref{eq: to put in family}. In particular, specializing at  $T=1$ recovers $\Phi(\phi, g_1W_{\pi_1}^\mathrm{new}, g_2 W_{\pi_2}^\mathrm{new};q^s)$.
\begin{prop}\label{prop: universal formula}
    Let $(\phi,g_1,g_2)\in\mathcal{S}(F^2,A)\times G\times G$ be a $(\pi_1\times\pi_2)$-integral datum. Then,
    \begin{align*}
        (1-q^{-2s})\Phi(\phi, g_1W_{\pi_1}^\mathrm{new}, &g_2 W_{\pi_2(T)}^\mathrm{new};q^s)\\
        &=P_{\pi_1,\pi_2}(T,q^s)a_{\pi_1,\pi_2}(T;q^s)+(q-1)b_{\pi_1,\pi_2}(T;q^s)
    \end{align*}
    as Laurent polynomials in $A[T,T^{-1},q^s,q^{-s}].$
    \begin{proof}
        Since $\phi$ is smooth and compactly supported, it takes finitely many values. Let $A_\phi$ be a finitely generated $\mathbf{Z}[\frac{1}{q},\mu_{\nu q^\tau}]$-subalgebra of $A$, containing the finitely many values of $\phi$ and the finitely many unitary character values mentioned in \Cref{def: integrality}. Then, \eqref{eq: to put in family} clearly holds with $A$ replaced by $A_\phi$. Since the algebra $A_\phi$ is finitely generated, we can always find a $u_0\in S^1$ which is transcendental over $\mathrm{Frac}(A_\phi)$, and hence $A_\phi[T,T^{-1}]\simeq A_\phi[u_0,u_0^{-1}]$ via the evaluation-at-$u_0$ map. Pulling back \eqref{eq: to put in family} through this isomorphism, for this particular choice of $u_0,$ gives the required equality as elements of $A_\phi[T,T^{-1},q^s,q^{-s}]$, and hence as elements of $A[T,T^{-1},q^s,q^{-s}]$.
    \end{proof}
\end{prop}

We now have all the necessary ingredients to prove the main result of this section. 
\begin{prop}\label{prop: fr}
    With $\pi_1,\pi_2$ as above, 
    $$\left\langle L(\pi_1\times\pi_2,s)^{-1}\right\rangle_{A[q^s,q^{-s}]}\subseteq I_A^\mathrm{new}(\pi_1,\pi_2)\subseteq \left\langle q-1, L(\pi_1\times\pi_2,s)^{-1}\right\rangle_{A[q^s,q^{-s}]}.$$
    \begin{proof}
        Let $(\phi,g_1,g_2)\in \mathcal{S}(F^2,A)\times G \times G$ be a $(\pi_1\times\pi_2)$-integral datum. We first prove the rightmost inclusion. For this, it suffices to show that $\Phi(\phi,g_1W_{\pi_1}^\mathrm{new},g_2W_{\pi_2}^\mathrm{new};q^s)\in \left\langle q-1, P_{\pi_1,\pi_2}(q^s)\right\rangle$. Clearly, if $q-1\in A^\times$ then this is simply \Cref{thm: integral GCD}. Thus, we can assume $q-1\not\in A^\times$. Let $\overline{A}:=A/(q-1)A$ and $\mathcal{A}:=\overline{A}[T,T^{-1}]$.
        By \Cref{prop: universal formula}, 
        \begin{align}\label{eq: prop PS}
         (1-q^{-2s})\Phi(\phi, g_1W_{\pi_1}^\mathrm{new}, &g_2 W_{\pi_2(T)}^\mathrm{new};q^s)=0\ \ \mathrm{in}\ \ \mathscr{A}:=\mathcal{A}[q^s,q^{-s}]/\overline{P}_{\pi_1,\pi_2}(T,q^s).
        \end{align}
         Write $1\leq d\leq 4$ for the degree of $P_{\pi_1,\pi_2}(T,q^s)$ as a polynomial in $q^{-s}$ with coefficients in $A[T,T^{-1}]$. We can always write $$P_{\pi_1,\pi_2}(T,q^s)=\prod_{i=1}^d(1-\lambda_iT^{\epsilon_i}q^{-s})$$
        for some $d\in\{1,2,4\}$, $\lambda_i\in A^\times$ and $\epsilon_i\in\{1,-1\}.$ Since we are assuming that $q-1\not\in A^\times$, we have $\lambda_i\in \overline{A}^\times.$ Hence, $\mathscr{A}$ is free of rank $d$ over $\mathcal{A}$ with basis $\{1,\dots, q^{-(d-1)s}\}.$ One easily computes that the determinant of the matrix corresponding to multiplication by $1-q^{-2s}=(1-q^{-s})(1+q^{-s})$ on $\mathscr{A}$ is given, up to a unit in $\mathcal{A},$ by 
        \begin{align}\label{eq: determinant}\prod_{i=1}^d(1-\lambda_i^2T^{2\epsilon_i})\in \mathcal{A}.\end{align}
        Finally, each term appearing in this product is a non-zero-divisor in $\mathcal{A}=\overline{A}[T,T^{-1}].$ Hence, \eqref{eq: determinant} is a non-zero divisor and so \eqref{eq: prop PS} implies
        $$\Phi(\phi, g_1W_{\pi_1}^\mathrm{new}, g_2 W_{\pi_2(T)}^\mathrm{new};q^s)\in\left\langle q-1,P_{\pi_1,\pi_2}(T,q^s)\right\rangle_{A[T,T^{-1},q^s,q^{-s}]}.$$
        Now, we can specialize at $T=1$ to obtain the required result.

        The leftmost inclusion follows easily from the proof of \Cref{prop: natural datum} and Table~\ref{table: 1}.
    \end{proof}
\end{prop}
\begin{rem}\label{rem: prin rf}
    It does not seem feasible to obtain a single exact description of $I_A^\mathrm{new}(\pi_1,\pi_2)$ for all pairs included in \Cref{prop: fr}. In particular, we do not expect the rightmost inclusion to always be an equality. 
\end{rem}
\subsection{Type (H) pairs}\label{sec: hf x hf}
We now turn our attention to the previously excluded case of two half-ramified principal-series representations. Looking at Table \ref{table: 3}, we restrict ourselves to those half-ramified principal-series representations whose ramified inducing characters multiply to an unramified character. As mentioned in \Cref{rem: hr x hr}, this case needs to be treated separately. We will still use the reinterpretation of the zeta integral from \cite[\S $3$]{GroutidesRepresent.Theory} and we will combine it with an evaluation argument that takes into account the behavior of the poles of the regularized integrals $\mathcal{I}_{\pi_1\times\pi_2}^\mathrm{new}$. At a certain boundary case, we will still need to deform.
\begin{prop}\label{prop: HR x HR}
    Let $\pi_1=I(\chi_1,\chi_2)$, $\pi_2=I(\mu_1,\mu_2)$ be half-ramified unitary principal-series representations with $c(\chi_2)=c(\mu_2)=c(\chi_1\mu_1)=0$. Then, 
    $$I_A^\mathrm{new}(\pi_1,\pi_2)=\left\langle q-1, L(\chi_1\mu_1,s)^{-1}\right\rangle_{A[q^s,q^{-s}]}.$$
    \begin{proof}
       After twisting each $\pi_i$ by an unramified character, and using the same argument as in the beginning of the proof of \Cref{prop: st obstruction}, it suffices to prove the statement for $\pi_1=I(\chi\omega_1,\chi^{-1})$ and $\pi_2=I(\mu\omega_2,\mu^{-1})$, with $c(\chi)=c(\mu)=0$, $c(\omega_i)>0$, $\omega_i(\varpi)=1$, and $c(\omega_1\omega_2)=0$ (i.e. $\omega_1\omega_2=1).$

       Let $(\phi,g_1,g_2)\in\mathcal{S}(F^2,A)\times G\times G$ be any $(\pi_1\times\pi_2)$-integral datum. By \cite[\S $3$]{GroutidesRepresent.Theory},
       \begin{align}\label{eq: reduction formula}
           (1-q^{-2s})Z(\phi,g_1 W_{\pi_1}^\mathrm{new},g_2 W_{\pi_2}^\mathrm{new};s)=\sum_\gamma n_\gamma V_\gamma q^{-m_\gamma s} \mathcal{I}_{\pi_1\times\pi_2}^\mathrm{new} (\gamma;s)
       \end{align}
       where $\gamma=(\gamma_1,\gamma_2)$ runs over a finite subset of $P_\mathrm{diag}\backslash (G\times G)/(K_{c(\pi_1)}\times K_{c(\pi_2)})$, $n_\gamma\in A$, $m_\gamma\in \mathbf{Z}$, $V_\gamma$ is a certain inverse volume factor with respect to a normalized Haar measure on $P$.
        Recall that in \textit{op. cit.}, the sum on the right hand side of \eqref{eq: reduction formula} is analyzed using the double coset representatives for $P_\mathrm{diag}\backslash(G\times G)/(K_{c(\pi_1)}\times K_{c(\pi_2)})$ of the form $\gamma=(z_1 g_{t,k_1,v_1},z_2 n g_{0,k_2,v_2})$ where $z_i\in Z$, $n\in N$, and the elements $g_{t,k_1,v_1},g_{0,k_2,v_2}\in G$ are indexed by $t\in\mathbf{Z},k_i\in\{0,\dots, c(\pi_i)\},$ and $v_i\in\mathcal{O}^\times$. The analysis in the proof of \cite[Proposition $4.1.15$]{GroutidesRepresent.Theory} is divided into three cases. 

       Firstly, the case $(k_1,k_2)=(0,0)$. In this case, the proof of \textit{loc. cit.} shows that $V_\gamma \mathcal{I}_{\pi_1\times\pi_2}^\mathrm{new}(\gamma;s)=a(q^s)+L(\chi\mu,s)(q-1)b(q^s)$ for some $a(q^s),b(q^s)\in A[q^s,q^{-s}].$

       Secondly, the case $(0,0)\neq (k_1,k_2)\neq (c(\pi_1),c(\pi_2))$. In this case, the proof of \textit{loc. cit.} shows that $V_\gamma \mathcal{I}_{\pi_1\times\pi_2}^\mathrm{new}(\gamma;s)=a(q^s)$ for some $a(q^s)\in A[q^s,q^{-s}]$.

       Finally, the case $(k_1,k_2)=(c(\pi_1),c(\pi_2))$. In this case, the proof of \textit{loc. cit.} shows that $V_\gamma \mathcal{I}_{\pi_1\times\pi_2}^\mathrm{new}(\gamma;s)=L(\chi^{-1}\mu^{-1},s)b(q^s)$ for some $b(q^s)\in A[q^s,q^{-s}].$

       Now, write $\chi\mu=|\cdot|^{-s_0}$ for some fixed $s_0\in\mathbf{C}$. We multiply \eqref{eq: reduction formula} by $L(\chi\mu,s)^{-1}=(1-q^{s_0}q^{-s}),$ to obtain 
       \begin{align}\label{eq: take residue}
          \frac{(1-q^{-2s})}{(1-q^{-s_0}q^{-s})}\Phi(\phi,g_1W_{\pi_1}^\mathrm{new}, g_2 W_{\pi_2}^\mathrm{new};q^s)
         =(1-q^{s_0}q^{-s})\sum_\gamma n_\gamma V_\gamma q^{-m_\gamma s} \mathcal{I}_{\pi_1\times\pi_2}^\mathrm{new} (\gamma;s).
       \end{align}
       Now, we further separate the proof into two subcases, based on whether $q^{2s_0}$ is equal to $1$ or not. 

       \textit{Case $1$ $(q^{2s_0}\neq 1)$:} In this case, both sides of \eqref{eq: take residue} are holomorphic at $s=s_0$. Combining this with the three possible scenarios, distinguished by the values of $(k_1,k_2)$, we see that, after evaluating at $s=s_0$, the left hand side of \eqref{eq: take residue} is $\Phi(\phi,g_1W_{\pi_1}^\mathrm{new}, g_2 W_{\pi_2}^\mathrm{new};q^{s_0})$, whereas the right hand side of \eqref{eq: take residue} is equal to $(q-1)b(q^{s_0})$ for some $b(q^s)\in A[q^s,q^{-s}]$. Since $q^{s_0}\in A^\times$ by construction, we deduce that $$\Phi(\phi,g_1W_{\pi_1}^\mathrm{new}, g_2 W_{\pi_2}^\mathrm{new};q^{s_0})\in(q-1)A.$$ Moreover, standard properties of Laurent polynomials and the definition of $s_0$ give
       $$\Phi(\phi,g_1W_{\pi_1}^\mathrm{new}, g_2 W_{\pi_2}^\mathrm{new};q^{s})-\Phi(\phi,g_1W_{\pi_1}^\mathrm{new}, g_2 W_{\pi_2}^\mathrm{new};q^{s_0})\in L(\chi\mu,s)^{-1}A[q^s,q^{-s}].$$
       Therefore, by \Cref{thm: integral GCD},
       $$\Phi(\phi,g_1W_{\pi_1}^\mathrm{new}, g_2 W_{\pi_2}^\mathrm{new};q^{s})\in \left\langle q-1,L(\chi\mu,s)^{-1}\right\rangle\subseteq A[q^s,q^{-s}].$$

       \textit{Case $2$ $(q^{2s_0}=1)$:} In this case, $1-q^{-2s}=1-q^{-2s_0}q^{-2s}=(1-q^{-s_0}q^{-s})(1+q^{-s_0}q^{-s})$. 
       In exactly the same way as in \Cref{sec: ps deformations}, but this time taking into account the different location of poles discussed above (in particular the boundary case $(k_1,k_2)=(c(\pi_1),c(\pi_2))$), we deform $\pi_2$ to obtain the identity
\begin{align}\label{eq: hf deformation}
    q^{-ms}&(1-q^{-2s})\Phi(\phi,g_1 W_{\pi_1}^\mathrm{new},g_2 W_{\pi_2(T)}^\mathrm{new};q^s)\\
   \nonumber &=(q-1)(1-T^{-1}q^{-s_0}q^{-s})a_{\pi_1,\pi_2}(T;q^s)+(1-Tq^{s_0}q^{-s})b_{\pi_1,\pi_2}(T;q^s)
\end{align}
       for some $m\in \mathbf{Z}$ and $a_{\pi_1,\pi_2}(T;q^s),b_{\pi_1,\pi_2}(T;q^s)\in A[T,T^{-1},q^s,q^{-s}].$ Since $q^{2s_0}=1$ by assumption, evaluating \eqref{eq: hf deformation} at $s=s_0$, we obtain the identity
       $$(q-1)(1-T^{-1})a_{\pi_1,\pi_2}(T;q^{s_0})+(1-T)b_{\pi_1,\pi_2}(T;q^{s_0})=0$$
       as elements of $A[T,T^{-1}]$. Hence, 
       $$b_{\pi_1,\pi_2}(T;q^{s_0})=T^{-1}(q-1)a_{\pi_1,\pi_2}(T;q^{s_0}),$$
       and setting $T=1$ gives 
       \begin{align}\label{eq: hf q minus one}
           b_{\pi_1,\pi_2}(1;q^{s_0})=(q-1)a_{\pi_1,\pi_2}(1;q^{s_0}).
       \end{align}
       Thus, setting $T=1$ in \eqref{eq: hf deformation} gives
       \begin{align*}
           q^{-ms}&(1-q^{-2s})\Phi(\phi,g_1 W_{\pi_1}^\mathrm{new},g_2 W_{\pi_2}^\mathrm{new};q^s)\\
   \nonumber &=(q-1)(1-q^{-s_0}q^{-s})a_{\pi_1,\pi_2}(1;q^s)+(1-q^{-s_0}q^{-s})b_{\pi_1,\pi_2}(1;q^s)
       \end{align*}
       and hence 
       \begin{align*}
           q^{-ms}&(1+q^{-s_0}q^{-s})\Phi(\phi,g_1 W_{\pi_1}^\mathrm{new},g_2 W_{\pi_2}^\mathrm{new};q^s)=(q-1)a_{\pi_1,\pi_2}(1;q^s)+b_{\pi_1,\pi_2}(1;q^s).
       \end{align*}
       Taking $s=s_0$ and using \eqref{eq: hf q minus one} gives the required result by proceeding as in Case $(1)$ above.

To conclude the proof it remains to show that both generators, $q-1$ and $L(\chi\mu,s)^{-1},$ are obtained by some choice of $\pi_1\times\pi_2$-integral data. By Table \ref{table: 1} and the proof of \Cref{prop: natural datum}, the generator $L(\chi\mu,s)^{-1}$ is obtained from the $(\pi_1\times\pi_2)$-integral datum $(\phi_\tau,1,1)$. For the generator $q-1$, we once again use work of Hsieh \cite{HsiehTripleproduct}. In particular, \cite[Lemma $6.3$]{HsiehTripleproduct} tells us that, up to units in $A$, we have $$\Phi(\mathbf{1}_{\varpi^\tau\mathcal{O}\times\mathcal{O}},W_{\pi_1}^\mathrm{new},W_{\pi_2}^\mathrm{new};q^s)=\frac{1}{q+1}.$$
       Hence, the $(\pi_1\times\pi_2)$-integral datum $((q^2-1)\mathbf{1}_{\varpi^\tau\mathcal{O}\times\mathcal{O}},1,1)$ computes $q-1$. 
    \end{proof}
\end{prop}
\subsection{Type (S) pairs}
Let $\chi$ and $\mu$ be unitary characters of $F^\times$ such that $c(\chi\mu)=0$. In this section, we consider the pair $\chi\mathrm{St}\times\mu\mathrm{St}$, which puts us in the second row of Table \ref{table: 3}.

\begin{prop}\label{prop: st obstruction}
    With notation as above, 
    \begin{align}
        I_A^\mathrm{new}(\chi\mathrm{St},\mu\mathrm{St})\subseteq\left\langle q-1,L(\chi\mu,s)^{-1}\right\rangle_{A[q^s,q^{-s}]}=\left\langle q-1,L(\chi\mu|\cdot|,s)^{-1}\right\rangle_{A[q^s,q^{-s}]}
    \end{align}
   with equality if $c(\chi)=c(\mu)=0$. Moreover, $L(\chi\mathrm{St}\times\mu\mathrm{St},s)^{-1}$ is always contained in $I_A^\mathrm{new}(\chi\mathrm{St},\mu\mathrm{St}).$
\begin{proof}
We start by setting $\pi_1=\chi\mathrm{St}$ and $\pi_2=\mu\mathrm{St}$. After unramified twists, it suffices to prove the result under the assumption $\chi(\varpi)=\mu(\varpi)=1$, i.e. $\mu=\chi^{-1}$. Let $(\phi,g_1,g_2)\in\mathcal{S}(F^2,A)\times G\times G$ be any $(\pi_1\times\pi_2)$-integral datum.
From \eqref{eq: zeta integral} 
\begin{align}\label{eq: prop1}
&Z(\phi,g_1W_{\pi_1}^\mathrm{new},g_2W_{\pi_2}^\mathrm{new};s)=\\
\nonumber&\int_{K}\int_{F^\times}\int_{F^\times}W_{\pi_1}^\mathrm{new}(\left[\begin{smallmatrix}
    y & \\
    & 1
\end{smallmatrix}\right]kg_1)W_{\pi_2}^\mathrm{new}(\left[\begin{smallmatrix}
    y & \\
    & 1
\end{smallmatrix}\right]kg_2)\phi((0,x)k)\omega(x)|x|^{2s}|y|^{s-1}\ dk\ d^\times x\ d^\times y,
\end{align}
we will isolate the section $$\int_{F^\times}\phi((0,x)k)\omega(x)|x|^{2s}\ d^\times x,\ \ k\in K.$$
Since $\phi$ is smooth, it is constant on a small enough neighborhood of $(0,0)$. In other words, we can choose a large enough integer $M$ such that $\phi(x_1,x_2)=\phi(0,0)$ for all $(x_1,x_2)\in\varpi^M\mathcal{O}^2.$ In particular, for any $k\in K$, $\phi((0,x)k)=\phi(0,0)$ for all $x\in\varpi^M\mathcal{O}.$ Thus, 
\begin{align*}
    \int_{F^\times}&\phi((0,x)k)\omega(x)|x|^{2s}\ d^\times x=\sum_{n\in\mathbf{Z}}q^{-2ns}\int_{\mathcal{O}^\times}\phi((0,u\varpi^n)k)\ d^\times u\\
    &=\left(\sum_{n<M} q^{-2ns}\int_{\mathcal{O}^\times}\phi((0,u\varpi^n)k)\ d^\times u\right)+\left(\phi(0,0)\sum_{n\geq M} q^{-2ns}\right)\\
    &= Q(q^s)+\phi(0,0)\frac{q^{-2Ms}}{1-q^{-2s}}
\end{align*}
where $Q(q^s)$ is in fact a Laurent polynomial since $\phi$ has compact  support. From
this, we see that
\begin{align}\label{eq: residue of section at 0}
    (1-q^{-s})\cdot \int_{F^\times}&\phi((0,x)k)|x|^{2s}\ d^\times x \Bigg |_{s=0}=\frac{\phi(0,0)}{2}.
\end{align}
We know that $s=0$ is not a pole of $L_\mathrm{reg}(\chi\mathrm{St}\times
\mu\mathrm{St},s)=(1-q^{-1}q^{-s})^{-1}$. Thus, combining \eqref{eq: residue of section at 0} with \eqref{eq: prop1}, we have, up to units in $A$,
\begin{align*}
&\Phi(\phi,g_1W_{\pi_1}^\mathrm{new},g_2W_{\pi_2}^\mathrm{new};1)=\frac{Z(g_1^{-1}\phi,W_{\pi_1}^\mathrm{new},g_1^{-1}g_2W_{\pi_2}^\mathrm{new};s)}{L(\pi_1\times \pi_2,s)}\bigg|_{s=0}\\
&=(q-1)\phi(0,0)\int_K\int_{F^\times}W_{\pi_1}^\mathrm{new}(\left[\begin{smallmatrix}
    y & \\
    & 1
\end{smallmatrix}\right]k)W_{\pi_2}^\mathrm{new}(\left[\begin{smallmatrix}
    y & \\
    & 1
\end{smallmatrix}\right]kg_1^{-1}g_2)|y|^{-1}\ dk\ d^\times y.
\end{align*}
In turn, this is equal to 
\begin{align*}
    (q-1)\phi(0,0)&\vol_G(K_\tau\cap K_\tau^{g_1^{-1}g_2})\\
   & \times\sum_{k} \int_{F^\times}W_{\pi_1}^\mathrm{new}(\left[\begin{smallmatrix}
    y & \\
    & 1
\end{smallmatrix}\right]k)W_{\pi_2}^\mathrm{new}(\left[\begin{smallmatrix}
    y & \\
    & 1
\end{smallmatrix}\right]kg_1^{-1}g_2)|y|^{-1}\ d^\times y,
\end{align*}
where $k$ runs through $K/K_\tau\cap K_\tau^{g_1^{-1}g_2}$. Note that each integral over $F^\times$ appearing above converges. By the integrality assumption on the datum $(\phi,g_1,g_2)$, the value $\phi(0,0)$ is contained in
\begin{align*}\frac{1}{\vol_G(\mathrm{Stab}_G(g_1^{-1}\phi)\cap K_\tau\cap K_\tau^{g_1^{-1}g_2})}A\subseteq \frac{1}{\vol_G(K_\tau\cap K_\tau^{g_1^{-1}g_2})}A.\end{align*}
Hence, $\Phi(\phi,g_1W_{\pi_1}^\mathrm{new},g_2W_{\pi_2}^\mathrm{new};1)$ is an $A$-multiple of
\begin{align*}
(q-1)\sum_{k\in K/K_\tau\cap K_\tau^{g_1^{-1}g_2}}\int_{F^\times}W_{\pi_1}^\mathrm{new}(\left[\begin{smallmatrix}
    y & \\
    & 1
\end{smallmatrix}\right]k)W_{\pi_2}^\mathrm{new}(\left[\begin{smallmatrix}
    y & \\
    & 1
\end{smallmatrix}\right]kg_1^{-1}g_2)|y|^{-1}\ d^\times y.
\end{align*}
But, $K\supseteq I_\tau\cap I_\tau^{g_1^{-1}g_2}\supseteq K_\tau\cap K_\tau^{g_1^{-1}g_2}$, and the group $I_\tau\cap I_\tau^{g_1^{-1}g_2}/ K_\tau\cap K_\tau^{g_1^{-1}g_2}$ contains a diagonal copy of $\mathcal{O}^\times/(1+\varpi\mathcal{O})\simeq\mathbf{F}_q^\times$ as a subgroup. Moreover, for every $u\in\mathbf{F}_q^\times$, and any $\gamma_1,\gamma_2\in G$, we have $W_{\pi_1}^\mathrm{new}(\mathrm{diag}(u,u)\gamma_1)W_{\pi_2}^\mathrm{new}(\mathrm{diag}(u,u)\gamma_2)=W_{\pi_1}^\mathrm{new}(\gamma_1)W_{\pi_2}^\mathrm{new}(\gamma_2)$ since $c(\chi\mu)=0$. Thus, $\Phi(\phi,g_1W_{\pi_1}^\mathrm{new},g_2W_{\pi_2}^\mathrm{new};1)$ is in fact an $A$-linear combination of terms of the form
\begin{align*}
    (q-1)^2\int_{F^\times}W_{\pi_1}^\mathrm{new}(\left[\begin{smallmatrix}
    y & \\
    & 1
\end{smallmatrix}\right]k)W_{\pi_2}^\mathrm{new}(\left[\begin{smallmatrix}
    y & \\
    & 1
\end{smallmatrix}\right]kg_1^{-1}g_2)|y|^{-1}\ d^\times y.
\end{align*}
Finally, \cite[Proposition $4.1.4$ \& Proposition $4.1.24$]{GroutidesRepresent.Theory} and their proofs show that each of the integrals
$$\int_{F^\times}W_{\pi_1}^\mathrm{new}(\left[\begin{smallmatrix}
    y & \\
    & 1
\end{smallmatrix}\right]k)W_{\pi_2}^\mathrm{new}(\left[\begin{smallmatrix}
    y & \\
    & 1
\end{smallmatrix}\right]kg_1^{-1}g_2)|y|^{-1}\ d^\times y\in \frac{1}{q-1}A.$$
This shows that $\Phi(\phi,g_1W_{\pi_1}^\mathrm{new},g_2W_{\pi_2}^\mathrm{new};1)\in (q-1)A.$ However, we know a priori by \Cref{thm: integral GCD} that the Laurent polynomial $\Phi(\phi,g_1W_{\pi_1}^\mathrm{new},g_2W_{\pi_2}^\mathrm{new};q^s)$ is contained in $A[q^s,q^{-s}]$. Hence the difference 
$$\Phi(\phi,g_1W_{\pi_1}^\mathrm{new},g_2W_{\pi_2}^\mathrm{new};q^s)-\Phi(\phi,g_1W_{\pi_1}^\mathrm{new},g_2W_{\pi_2}^\mathrm{new};1)\in (1-q^{-s})A[q^s,q^{-s}],$$
and $1-q^{-s}=L(\chi\mu,s)^{-1}$.
From this, we deduce that $$\Phi(\phi,g_1W_{\pi_1}^\mathrm{new},g_2W_{\pi_2}^\mathrm{new};q^s)\in \left\langle q-1,L(\chi\mu,s)^{-1}\right\rangle\subseteq A[q^s,q^{-s}]$$
for any $(\pi_1\times\pi_2)$-integral datum.

What remains to be shown, in the case where $\chi$ and $\mu$ are unramified (i.e. $\chi=\mu=1, \mathrm{\ and\ }\pi_1=\pi_2=\mathrm{St})$, is that both generators of the ideal above are obtained for some choices of $(\mathrm{St}\times\mathrm{St})$-integral data. We begin with $1-q^{-s}$. By Table \ref{table: 1}, and the proof of \Cref{prop: natural datum}, we have 
$$\Phi(\phi_1,W_{\pi_1}^\mathrm{new},W_{\pi_2}^\mathrm{new};q^s)=\frac{Z(\phi_1,W_{\pi_1}^\mathrm{new},W_{\pi_2}^\mathrm{new};s)}{L(\mathrm{St}\times\mathrm{St},s)}=1-q^{-s}.$$
Thus, the $(\mathrm{St}\times\mathrm{St})$-integral datum $(\phi_1,1,1)$ computes to the generator $1-q^{-s}$. This same calculation also shows that $L(\chi\mathrm{St}\times\mu\mathrm{St},s)^{-1}\in I_A^\mathrm{new}(\chi\mathrm{St},\mu\mathrm{St})$ whenever $\chi$ and $\mu$ are ramified.

Finally, we deal with $q-1.$ From the proof of  \cite[Proposition $6.9$]{HsiehTripleproduct}, in particular ``subcase (a)'', and \cite[Lemma $6.5$] {chen2020primitive}, we know that 
$$\Phi(\mathbf{1}_{\varpi\mathcal{O}\times\mathcal{O}},W_{\pi_1}^\mathrm{new},W_{\pi_2}^\mathrm{new};q^s)=\frac{1}{q+1}.$$
Thus, the $(\mathrm{St}\times\mathrm{St})$-integral datum $((q^2-1)\mathbf{1}_{\varpi\mathcal{O}\times\mathcal{O}},1,1)$ computes $q-1$ as required. 
\end{proof}
\end{prop}
\begin{rem}
    Similarly to \Cref{rem: prin rf}, it is not clear whether for ramified twists the inclusion in \Cref{prop: st obstruction} is an equality. 
\end{rem}

\subsection{Type (C) pairs}

In this section, we deal with the last remaining case appearing in Table \ref{table: 3}, namely the case where $\pi_1$ is supercuspidal and $\pi_2$ is an unramified twist of $\pi_1^\vee.$ Our argument in this case will be slightly similar to the case of two Steinberg representations encountered in the previous section. However, we will also have to utilize Jacquet's $\GL(2)\times \GL(2)$ functional equation (\Cref{thm: functional eq}), and a special case of a result of Bernstein on the standard $\GL(2)$-invariant bilinear pairing between $\pi$ and $\pi^\vee$ which we recall below. 

Let $B:\mathcal{W}(\pi,\psi)\times \mathcal{W}(\pi^\vee,\psi^{-1})\rightarrow\mathbf{C}$ denote the bilinear pairing 
$$B(W_1,W_2):=\int_{F^\times} W_1(\left[\begin{smallmatrix}
    y & \\
    & 1
\end{smallmatrix}\right])W_2(\left[\begin{smallmatrix}
    y & \\
    & 1
\end{smallmatrix}\right])\ d^\times y.$$
Since $\pi$ is supercuspidal, the integral is well-defined, and is clearly $P$-invariant.
\begin{thm}\emph{(\cite{Bernstein})}\label{thm: bernstein}
    The bilinear pairing $B$ is $G$-invariant and non-zero. In particular, it coincides, up to scalars, with the standard pairing between $\pi$ and $\pi^\vee$.
    \begin{proof}
        The $G$-invariance is \cite[Theorem $A$]{Bernstein}. The fact that $B\neq 0$ follows from the fact that $B(W_\pi^\mathrm{new},W_{\pi^\vee}^\mathrm{new})=1$.
    \end{proof}
\end{thm}
We will now prove the following technical lemma which will be essential in our ideal bound.
\begin{lem}\label{lemm: functional eq}
    Let $\phi_0:=\mathbf{1}_{\mathcal{O}^2}$. Then, we have the identity 
    $$\Phi(\phi_0,W_{\pi}^\mathrm{new}, W_{\pi^\vee}^\mathrm{new};1)=q^{-a(\pi\times\pi^\vee)/2}\frac{L(\pi\times\pi^\vee,1)^{-1}}{1-q^{-2}}$$
    where $a(\pi\times\pi^\vee)\in\mathbf{Z}$ is the Rankin-Selberg conductor. 
    \begin{proof}
        We begin by simplifying the left-hand side of the functional equation of \Cref{thm: functional eq} with $\phi=\phi_0$. Letting $d:=\mathrm{diag}(-1,1)\in K$, we have the chain of equalities
        \begin{align*}
Z(\widehat{\phi_0},\widehat{W}_1,\widehat{W}_2;1-s)&=\int_{N\backslash G} W_1(w\ ^tg^{-1}) W_2(w\ ^tg^{-1})\phi_0((0,1)g)|\det(g)|^{1-s}\ dg\\
        &=\int_{N\backslash G} W_1(dgdw)W_2(dgdw)\phi_0((0,1)g)|\det(g)|^{1-s}\ dg\\
        &=Z(\phi_0,W_1,W_2;1-s)
        \end{align*}
        where the first equality follows from the fact that $\widehat{\phi_0}=\phi_0$ and the second equality follows from the fact that $w\ ^tg^{-1}=\mathrm{diag}(\det(g)^{-1},\det(g)^{-1})dgdw$ and $\omega_\pi\omega_{\pi^\vee}=1$. The third equality follows from a change of variables $g\mapsto dgd=d^{-1}gd$ (\textit{cf.} \cite[\S $2.12(1)$]{jacquet1983rankin}) followed by a change of variables $g\mapsto gw$.
        Applying this with $W_1=W_{\pi}^\mathrm{new}$ and $W_2=W_{\pi^\vee}^\mathrm{new}$, the functional equation becomes
        \begin{align}\label{eq: functional equ special case}
\Phi(\phi_0,W_\pi^\mathrm{new},W_{\pi^\vee}^\mathrm{new};q^{1-s})=\omega_{\pi^\vee}(-1)\varepsilon(\pi\times\pi^\vee,\psi,s)\frac{Z(\phi_0,W_\pi^\mathrm{new},W_{\pi^\vee}^\mathrm{new};s)}{L(\pi\times\pi^\vee,s)}.
        \end{align}
        Both sides are entire in $s$. Moreover, $Z(\phi_0,W_{\pi}^\mathrm{new},W_{\pi^\vee}^\mathrm{new};s)$ is holomorphic at $s=1$, and the usual unfolding of the Rankin-Selberg zeta integral \eqref{eq: zeta integral} gives
        \begin{align*}
Z(\phi_0,W_\pi^\mathrm{new},W_{\pi^\vee}^\mathrm{new};1)&=\frac{1}{1-q^{-2}}\int_K\int_{F^\times} W_\pi^\mathrm{new}(\left[\begin{smallmatrix}
    y & \\
    & 1
\end{smallmatrix}\right]k)W_{\pi^\vee}^\mathrm{new}(\left[\begin{smallmatrix}
    y & \\
    & 1
\end{smallmatrix}\right]k)\ d^\times y\ dk\\
&=\frac{1}{1-q^{-2}}\int_{F^\times} W_\pi^\mathrm{new}(\left[\begin{smallmatrix}
    y & \\
    & 1
\end{smallmatrix}\right])W_{\pi^\vee}^\mathrm{new}(\left[\begin{smallmatrix}
    y & \\
    & 1
\end{smallmatrix}\right])\ d^\times y
\\
&=\frac{1}{1-q^{-2}},
        \end{align*}
        where the factor of $\frac{1}{1-q^{-2}}$ comes from the integral $\int_{F^\times} \phi_0(0,x)|x|^2\ d^\times x$, the second equality follows from \Cref{thm: bernstein}, and the third equality follows from Table \ref{table: 1}. Thus, taking $s=1$ in \eqref{eq: functional equ special case} we obtain the identity
    \begin{align*}
    \Phi(\phi_0,W_\pi^\mathrm{new},W_{\pi^\vee}^\mathrm{new};1)=\omega_{\pi^\vee}(-1)\varepsilon(\pi\times\pi^\vee,\psi,1)\frac{L(\pi\times\pi^\vee,1)^{-1}}{1-q^{-2}}.
    \end{align*}
    Finally, the epsilon factor $\varepsilon(\pi\times\pi^\vee,\psi,1)$ can again be computed using \cite[\S $1.1$ \& \S $1.3$]{epsilonBushnellHenniart}, and is equal to $\omega_{\pi}(-1)q^{-a(\pi\times\pi^\vee)/2}$. The required identity now follows.
    \end{proof}
\end{lem}

\begin{prop}\label{prop: supercuspidal}
    Let $\pi_1$ be a supercuspidal representation and $\pi_2$ an unramified twist of $\pi_1^\vee$. Let $\eta$ be the unramified non-trivial quadratic character of $F^\times.$ Then, 
    \begin{align}
        I_A^\mathrm{new}(\pi_1,\pi_2)=\left\langle q^{t_{\pi_i}}-1, L(\pi_1\times\pi_2,s)^{-1} \right\rangle_{A[q^s,q^{-s}]},
    \end{align}
    where the constant $t_{\pi_i}$ is $1$ if $\pi_i\not\simeq\eta\pi_i$ and $2$ if $\pi_i\simeq\eta\pi_i$.
    \begin{proof}
        As usual, it suffices to prove this up to unramified twists. Thus, we will assume $\pi_1=\pi$ and $\pi_2=\pi^\vee$. Let $(\phi,g_1,g_2)\in \mathcal{S}(F^2,A)\times G\times G$ be a datum which, for now, we don't require to be $(\pi_1\times\pi_2)$-integral. An argument similar to the one at the beginning of the proof of \Cref{prop: st obstruction} gives
        \begin{align}\label{eq: another bilinear form}
\nonumber\Phi(\phi,g_1W_\pi^\mathrm{new}&,g_2W_{\pi^\vee}^\mathrm{new};1)\\
\nonumber&=\frac{\phi(0,0)}{(2/t_\pi)}\int_K\int_{F^\times}W_\pi^\mathrm{new}(\left[\begin{smallmatrix}
    y & \\
    & 1
\end{smallmatrix}\right]k)W_{\pi^\vee}^\mathrm{new}(\left[\begin{smallmatrix}
    y & \\
    & 1
\end{smallmatrix}\right]kg_1^{-1}g_2)|y|^{-1}\ d^\times y\ dk\\
&=\frac{\phi(0,0)}{(2/t_\pi)}\int_{NZ\backslash G} W_\pi^\mathrm{new}(\gamma )W_{\pi^\vee}^\mathrm{new}(\gamma g_1^{-1}g_2)\ d\gamma
        \end{align}
        where the measure $d\gamma$ is uniquely determined by $d^\times y$ and $dk$. Notice that the integral in \eqref{eq: another bilinear form} gives rise to another bilinear form
        \begin{align*}
            \mathcal{B}:\mathcal{W}(\pi,\psi)\times\mathcal{W}(\pi^\vee,\psi^{-1})&\rightarrow\mathbf{C}\\
            (W_1,W_2)&\mapsto \int_{NZ\backslash G} W_1(\gamma)W_2(\gamma)\ d\gamma
        \end{align*}
        which is $G$-invariant by construction and non-zero (\textit{cf.} \cite[\S $2$]{IchinoLapid}). Thus, up to a non-zero scalar, it coincides with the pairing $B$. Since $B(W_{\pi}^\mathrm{new},W_{\pi^\vee}^\mathrm{new})=1$, it follows that $\mathcal{B}(W_{\pi}^\mathrm{new},W_{\pi^\vee}^\mathrm{new})\neq 0$ and 
        the normalized pairing $$\mathcal{W}(\pi,\psi)\times\mathcal{W}(\pi^\vee,\psi^{-1})\rightarrow\mathbf{C},\ (W_1,W_2)\mapsto \frac{\mathcal{B}(W_1,W_2)}{\mathcal{B}(W_{\pi}^\mathrm{new},W_{\pi^\vee}^\mathrm{new})}$$
        coincides with the pairing $B$. Returning to \eqref{eq: another bilinear form}, we can rewrite it as 
        \begin{align}\label{eq: 22}
\Phi(\phi,g_1W_\pi^\mathrm{new},g_2W_{\pi^\vee}^\mathrm{new};1)&=\frac{\phi(0,0)}{(2/t_\pi)}\mathcal{B}(W_\pi^\mathrm{new},g_1^{-1}g_2W_{\pi^\vee}^\mathrm{new})\\
\label{eq: 23}&=\frac{\phi(0,0)}{(2/t_\pi)}B(W_\pi^\mathrm{new},g_1^{-1}g_2W_{\pi^\vee}^\mathrm{new})\mathcal{B}(W_\pi^\mathrm{new},W_{\pi^\vee}^\mathrm{new}).
        \end{align}
        In particular, \eqref{eq: 22} holds for $(\phi,g_1,g_2)=(\phi_0,1,1)$. Hence $\Phi(\phi_0,W_\pi^\mathrm{new},W_{\pi^\vee}^\mathrm{new};1)=\frac{1}{(2/t_\pi)}\mathcal{B}(W_\pi^\mathrm{new},W_{\pi^\vee}^\mathrm{new})$. Combining this with \eqref{eq: 23} and \Cref{lemm: functional eq}, we obtain
        \begin{align}\label{eq: 24}
            \Phi(\phi,g_1W_\pi^\mathrm{new},g_2W_{\pi^\vee}^\mathrm{new};1)=\phi(0,0)B(W_\pi^\mathrm{new},g_1^{-1}g_2W_{\pi^\vee}^\mathrm{new})q^{-a(\pi\times\pi^\vee)/2}\frac{1-q^{-t_\pi}}{1-q^{-2}}.
        \end{align}
        
        We now \textit{claim} that if $(\phi,g_1,g_2)$ is $(\pi_1\times\pi_2)$-integral, then 
$$\phi(0,0)B(W_\pi^\mathrm{new},g_1^{-1}g_2W_{\pi^\vee}^\mathrm{new})\frac{1}{1-q^{-2}}\in A.$$
        By assumption, if $(\phi,g_1,g_2)$ is $(\pi_1\times\pi_2)$-integral, then $\phi(0,0)=[K:K_\tau][K_\tau: K_\tau\cap K_\tau^{g_1^{-1}g_2}]C$ for some $C\in A$, which we might as well take to be $1.$ Since $[K:K_\tau]$ is a multiple of $q^2-1$, to prove the claim it suffices to show that $$[K_\tau:K_\tau\cap K_\tau^{g_1^{-1}g_2}]B(W_\pi^\mathrm{new},g_1^{-1}g_2W_{\pi^\vee}^\mathrm{new})\in A.$$
        To see this, consider the integral $$Z(\mathbf{1}_{\varpi^\tau\mathcal{O}\times (1+\varpi^\tau\mathcal{O})},W_\pi^\mathrm{new},g_1^{-1}g_2W_{\pi^\vee}^\mathrm{new};s),$$
        which is entire in $s$. Applying the usual unfolding \eqref{eq: zeta integral} and using the fact that $\omega_\pi\omega_{\pi^\vee}=1$ together with \Cref{eq: lemma support of section} and the proof of \Cref{prop: natural datum}, we have 
        \begin{align*}
            Z&(\mathbf{1}_{\varpi^\tau\mathcal{O}\times (1+\varpi^\tau\mathcal{O})},W_\pi^\mathrm{new},g_1^{-1}g_2W_{\pi^\vee}^\mathrm{new};1)\\
            &=\mathrm{vol}_G(K_\tau\cap K_\tau^{g_1^{-1}g_2})\sum_{k\in K_\tau/K_\tau\cap K_\tau^{g_1^{-1}g_2}} B(kW_\pi^\mathrm{new},kg_1^{-1}g_2 W_{\pi^\vee}^\mathrm{new})\\
            &=\mathrm{vol}_G(K_\tau\cap K_\tau^{g_1^{-1}g_2})[K_\tau:K_\tau\cap K_\tau^{g_1^{-1}g_2}]B(W_\pi^\mathrm{new},g_1^{-1}g_2 W_{\pi^\vee}^\mathrm{new})
        \end{align*}
        where the second equality follows from the $G$-invariance of $B$. But now the claim follows from \Cref{thm: integral GCD} since $(\mathrm{vol}_G(K_\tau\cap K_\tau^{g_1^{-1}g_2})^{-1}\mathbf{1}_{\varpi^\tau\mathcal{O}\times (1+\varpi^\tau\mathcal{O})},1,g_1^{-1}g_2)$ is a $(\pi_1\times\pi_2)$-integral datum by construction. Hence, \eqref{eq: 24} implies that $$\Phi(\phi,g_1W_\pi^\mathrm{new},g_2W_{\pi^\vee}^\mathrm{new};1)\in (q^{t_\pi}-1)A.$$
         Moreover, if $t_\pi=2$, then $W_{\pi}^\mathrm{new}$ (and $W_{\pi^\vee}^\mathrm{new}$) vanish on elements $g\in G$ with $v(\det(g))$ odd. Thus, \Cref{thm: integral GCD} implies that
\begin{align}\label{eq: 25}\Phi(\phi,g_1W_\pi^\mathrm{new},g_2W_{\pi^\vee}^\mathrm{new};q^s)\in \left\langle \Phi(\phi,g_1W_\pi^\mathrm{new},g_2W_{\pi^\vee}^\mathrm{new};1),L(\pi\times\pi^\vee,s)^{-1}\right\rangle_{A[q^s,q^{-s}]}.\end{align}
        Combining these two, the inclusion $I_A^\mathrm{new}(\pi,\pi^\vee)\subseteq \left\langle q^{t_\pi}-1, L(\pi\times\pi^\vee,s)^{-1} \right\rangle_{A[q^s,q^{-s}]}$ follows. 

        We now prove the reverse inclusion. By the proof of \Cref{prop: natural datum} and Table \ref{table: 1}, we have 
        $$\Phi(\phi_\tau,W_{\pi}^\mathrm{new},W_{\pi^\vee}^\mathrm{new};q^s)=L(\pi\times \pi^\vee,s)^{-1}\in I_A^\mathrm{new}(\pi,\pi^\vee).$$
        Thus it remains to show that $q^{t_\pi}-1\in I_A^\mathrm{new}(\pi,\pi^\vee).$ For this, consider the integral datum $(\vol_G(K_\tau)^{-1}\phi_0,1,1)$. By \Cref{thm: integral GCD} $\Phi(\vol_G(K_\tau)^{-1}\phi_0,W_\pi^\mathrm{new},W_{\pi^\vee}^\mathrm{new};q^s)\in I_A^\mathrm{new}(\pi,\pi^\vee)$. Combining this with \eqref{eq: 25} and the fact that $L(\pi\times\pi^\vee,s)^{-1}\in I_A^\mathrm{new}(\pi,\pi^\vee)$, we  see that $\Phi(\vol_G(K_\tau)^{-1}\phi_0,W_\pi^\mathrm{new},W_{\pi^\vee}^\mathrm{new};1)\in I_A^\mathrm{new}(\pi,\pi^\vee)$. But, by \Cref{lemm: functional eq} $\Phi(\vol_G(K_\tau)^{-1}\phi_0,W_\pi^\mathrm{new},W_{\pi^\vee}^\mathrm{new};1)$ is, up to units in $A$, equal to $q^{t_\pi}-1$. This concludes the proof.
    \end{proof}
\end{prop}
\begin{rem}
    The bilinear pairing arguments combined with the functional equation used to deal with the case of \Cref{prop: supercuspidal} could also be tweaked to obtain the main inclusion in \Cref{prop: st obstruction}. However, the proof we gave there is simpler as it utilizes results on the Steinberg-behavior of the regularized integrals established in \cite{GroutidesRepresent.Theory}.
\end{rem}
\subsection{Further analysis in types (P) and (rS)}
In types \textbf{(H)}, \textbf{(uS)} and \textbf{(C)}, we have obtained an explicit $A$-integral (actually $\mathbf{Z}$-integral) element in the ideal $I_A^\mathrm{new}(\pi_1,\pi_2)$, namely $q-1, q-1$ and $q^{t_\pi}-1$ ($t_\pi\in\{1,2\}$) respectively. In the remaining types, \textbf{(P)} and \textbf{(rS)}, our methods so far have not allowed us to obtain such an integral element. 
\subsubsection{Unramified product of central characters} In this section, we will exhibit such $A$-integral elements in $I_A^\mathrm{new}(\pi_1,\pi_2)$, for $(\pi_1,\pi_2)$ of type \textbf{(P)} or \textbf{(rS)}, under the additional assumption that the product of central characters $\omega_1\omega_2$ is unramified. Of course in type \textbf{(rS)} this assumption is part of the definition. In this case, i.e. when  $\omega$ is unramified, we are able to use an approach introduced in Kim's thesis \cite{kim2010test} in order to exhibit two explicit polynomials in $q^s$ which lie in $I_A^\mathrm{new}(\pi_1,\pi_2)$. Then, we compute a certain resultant to obtain an explicit constant, depending on the pair $(\pi_1,\pi_2)$, which is always contained in $I_A^\mathrm{new}(\pi_1,\pi_2)$.

\begin{defn}\emph{(\cite[\S $5.1.2$]{kim2010test})} Define the following Schwartz functions:
\begin{enumerate}
    \item $\phi_\tau^*:=\mathbf{1}_{\mathcal{O}^\times\times\varpi^\tau\mathcal{O}}\in \mathcal{S}(F^2,A)$.
    \item $\psi_\tau^\times\in \mathcal{S}(F^2,A)$ by imposing that its Fourier transform $\widehat{\psi_\tau^\times}=\phi_\tau^*$.
\end{enumerate}
\end{defn}
\begin{rem}
    In the notation of \cite{kim2010test}, these Schwartz functions are denoted by $\Phi_0^*$ and $\Psi_0^0$ respectively.
\end{rem}
\begin{lem}
    The Schwartz function $\psi_\tau^\times$ is stabilized by $K_\tau$.
    \begin{proof}
        Fourier inversion gives 
        $$\psi_\tau^\times(x,y)=q^{-\tau}(\mathbf{1}_\mathcal{O}(x)-q^{-1}\mathbf{1}_{\varpi^{-1}\mathcal{O}}(x))\mathbf{1}_{\varpi^{-\tau}\mathcal{O}}(y).$$
        This is exactly the computation in \cite[Remark $5.1.3(2)$]{kim2010test} (with $l=0$ in the notation of \textit{loc. cit.}). Then, a standard matrix computation shows that this is stabilized by $K_\tau$.
    \end{proof}
\end{lem}
Let $C_\tau:=\vol_G(K_\tau)^{-1}=q^{2(\tau-1)}(q^2-1)$. The above lemma shows that the datum $(C_\tau\psi_\tau^\times,1,1)$ is $(\pi_1\times\pi_2)$-integral. 
\begin{lem}\label{lem: Kim}
    Suppose $(\pi_1,\pi_2)$ is of type \emph{\textbf{(P)}} or \emph{\textbf{(rS)}} and that $\omega_1\omega_2$ is unramified. Then,
$$\Phi(C_\tau\psi_\tau^\times,W_{\pi_1}^\mathrm{new},W_{\pi_2}^\mathrm{new};q^s)=v(q-1)L(\pi_1^\vee\times\pi_2^\vee,1-s)^{-1}$$
for some $v\in A[q^s,q^{-s}]^\times.$ In particular, $(q-1)L(\pi_1^\vee\times\pi_2^\vee,1-s)^{-1}\in I_A^\mathrm{new}(\pi_1,\pi_2).$
    \begin{proof}
         From the functional equation of \Cref{thm: functional eq} applied with $C_\tau\psi_\tau^\times$ and the Whittaker newvectors, we obtain
        \begin{align}
\Phi(C_\tau\psi_\tau^\times,W_{\pi_1}^\mathrm{new}&,W_{\pi_2}^\mathrm{new};q^s)=\\
&\nonumber\omega_2(-1)^{-1}\varepsilon(\pi_1\times\pi_2,\psi,s)^{-1}C_\tau\frac{Z(\phi_\tau^*,\widehat{W_{\pi_1}^\mathrm{new}},\widehat{W_{\pi_2}^\mathrm{new}};1-s)}{L(\pi_1^\vee\times\pi_2^\vee,1-s)}.
        \end{align}
        The value $\omega_2(-1)$ is clearly in $A^\times$. Moreover, because of our construction of the algebra  $A=A_{\pi_1,\pi_2}$ in \cite{GroutidesRepresent.Theory}, and standard properties of epsilon-factors, we also have that $\varepsilon(\pi_1\times\pi_2,\psi,s)=\varepsilon(\pi_1\times\pi_2,\psi,1/2)q^{-a(\pi_1\times\pi_2)(s-1/2)}$ is an element of $A[q^{s},q^{-s}]^\times$. The main part of the lemma now follows from \cite[($5.16$)]{kim2010test} with $l=0$ and the behavior of the newvector in the Kirillov model, i.e. the fact that at least one of the newvectors $W_{\pi_i}^\mathrm{new}$ is given by $\mathbf{1}_{\mathcal{O}^\times}$ in the Kirillov model of $\pi_i$.  One small remark needs to be made. The setting of \cite[$5.1.2$]{kim2010test}, from which formula $(5.16)$ is taken, assumes that $\pi_2\simeq\pi_1^\vee$, in particular that $\omega_1\omega_2=1$. However, it follows from Kim's computations that formula $(5.16)$ (for $l=0)$ remains equally valid for any unramified $\omega_1\omega_2$. 
    \end{proof}
\end{lem}
\begin{prop}\label{prop: integral elements}
    Suppose $(\pi_1,\pi_2)$ is of type \emph{\textbf{(P)}} or \emph{\textbf{(rS)}} and that $\omega_1\omega_2$ is unramified.
    \begin{enumerate}
        \item Suppose $(\pi_1,\pi_2)=(\chi\mathrm{St},\mu\mathrm{St})$ is of type \emph{\textbf{(rS)}}. Then,
        $$(q-1)^2(q^2-1)(q^3-1)\in I_A^\mathrm{new}(\pi_1,\pi_2).$$
        \item Suppose $(\pi_1,\pi_2)=(\chi\mathrm{St},I(\mu_1,\mu_2))$ is of type \emph{\textbf{(P)}} and hence necessarily both $\chi\mu_i$ are unramified. Write $a_i:=(\chi\mu_i)(\varpi)\in A^\times$. Then, 
        $$(q-1)(q^2-1)(q^2a_2-a_1)(q^2a_1-a_2)\in I_A^\mathrm{new}(\pi_1,\pi_2).$$
        \item Suppose $(\pi_1,\pi_2)=(I(\chi_1,\chi_2),I(\mu_1,\mu_2))$ is of type \emph{\textbf{(P)}} and thus necessarily either exactly two opposite pairs $\chi_i\mu_j$ are unramified, or all pairs are. In either case, if we write $L(\pi_1\times\pi_2,s)^{-1}=\prod_{i=1}^d(1-a_iq^{-s})$, with $d\in\{2,4\}$, then
        $$(q-1)^2\prod_{\substack{1\leq i,j \leq d\\ i\neq j}}(a_iq-a_j)\in I_A^\mathrm{new}(\pi_1,\pi_2).$$
    \end{enumerate}
    \begin{proof}
        \textit{Part $(1)$.} Set $a:=(\chi\mu)(\varpi)\in A^\times$. We have 
        \begin{align*}
            L(\pi_1\times\pi_2,s)^{-1}&=(1-aq^{-s})(1-aq^{-1}q^{-s})\\
            L(\pi_1^\vee\times\pi_2^\vee,1-s)^{-1}&=(1-a^{-1}q^{-1}q^{s})(1-a^{-1}q^{-2}q^{s}).
        \end{align*}
        Define $F(q^s):=q^{2s}L(\pi_1\times\pi_2,s)^{-1}=(q^s-a)(q^s-q^{-1}a)\in A[q^s]$ and $G(q^s):=q^3a^2L(\pi_1^\vee\times\pi_2^\vee,1-s)^{-1}=(q^s-qa)(q^s-q^2a)\in A[q^s].$ Then, $G(q^s)-F(q^s)$ is divisible by $q^2-1$ in $A[q^s]$ and we set $H(q^s):=(G(q^s)-F(q^s))/(q^2-1)\in A[q^s].$ One computes that the resultant $\mathrm{Res}(F(q^s),H(q^s))$ is given, up to a unit in $A$, by $(q-1)(q^3-1)$. Since the resultant of two polynomials is a Bezout combination of them, we have that $(q-1)(q^3-1)=A(q^s)F(q^s)+B(q^s)H(q^s)$ for some $A(q^s),B(q^s)\in A[q^s].$ After multiplying both sides by $(q^2-1)$ and substituting $(q^2-1)H(q^s)=G(q^s)-F(q^s)$, the result follows from \Cref{lem: Kim}, and the fact that $L(\pi_1\times\pi_2,s)^{-1}\in I_A^\mathrm{new}(\pi_1,\pi_2)$ which we already knew by \Cref{prop: st obstruction}.

        \textit{Part $(2)$.} Set $b_i:=q^{-1/2}a_i\in A^\times$. We have 
        \begin{align*}
             L(\pi_1\times\pi_2,s)^{-1}&=(1-b_1q^{-s})(1-b_2q^{-s})\\
             L(\pi_1^\vee\times\pi_2^\vee,1-s)^{-1}&=(1-b_1^{-1}q^{-2}q^s)(1-b_2^{-1}q^{-2}q^s)
        \end{align*}
        as elements of $A[q^s,q^{-s}].$ Similarly to part $(1)$, define $F(q^s):=q^{2s}L(\pi_1\times\pi_2,s)^{-1}=(q^s-b_1)(q^s-b_2)\in A[q^s]$ and $G(q^s):=q^4b_1b_2L(\pi_1^\vee\times\pi_2^\vee,1-s)^{-1}=(q^s-b_1q^2)(q^s-b_2q^2)\in A[q^s].$ We can once again define $H(q^s):=(G(q^s)-F(q^s))/(q^2-1)\in A[q^s]$, and compute that the resultant $\mathrm{Res}(F(q^s),H(q^s))$ is given, up to a unit in $A$, by $(q^2a_2-a_1)(q^2a_1-a_2)$. The result now follows in exactly the same manner as part $(1)$, using \Cref{lem: Kim} and \Cref{prop: fr}.

        \textit{Part $(3)$}. This follows in exactly the same fashion as the previous two parts. The only difference is that after defining the corresponding $F(q^s)\in A[q^s]$ and $G(q^s)\in A[q^s]$, the difference $G(q^s)-F(q^s)$ is only divisible by $(q-1)$ in $A[q^s]$.
    \end{proof}
\end{prop}
The results of the preceding proposition can be rephrased in the following way. If $(\pi_1,\pi_2)$ is either of type \textbf{(P)} or \textbf{(rS)}, define \begin{align}\label{eq: constant lambda}\lambda:=\begin{dcases}
    q,\ &\mathrm{if\ }\pi_i\ \mathrm{are\ both\ principal\text{-}series\ representations}\\
    q^2,\ &\mathrm{otherwise.}
\end{dcases}\end{align}
If we write $L(\pi_1\times\pi_2,s)^{-1}=\prod_{i=1}^d(1-a_iq^{-s})$, then \Cref{prop: integral elements} says
\begin{align}
   (q-1)(\lambda-1)\prod_{\substack{1\leq i,j\leq d\\ i\neq j}}(\lambda a_i-a_j)\in I_A^\mathrm{new}(\pi_1,\pi_2).
\end{align}
\subsubsection{Ramified product of central characters} Within type \textbf{(P)}, the following pairs have a ramified product of central characters and thus are not covered by the previous section.
\begin{enumerate}
    \item\label{eq: item 1} $(\pi_1,\pi_2)=(\chi\mathrm{St}, I(\mu_1,\mu_2))$ with $\chi\mu_1$ unramified and $\chi\mu_2$ ramified. This is equivalent to $L(\pi_1\times\pi_2,s)^{-1}$ having degree $1$ as a polynomial in $q^{-s}$. 
    \item\label{eq: item 2} $(\pi_1,\pi_2)=(I(\chi_1,\chi_2), I(\mu_1,\mu_2))$ with (without loss of generality) $\chi_1\mu_1$ unramified, and the other $3$ cross products of characters ramified. This is equivalent to $L(\pi_1\times\pi_2,s)^{-1}$ having degree $1$ as a polynomial in $q^{-s}$.
    \item\label{eq: item 3} $(\pi_1,\pi_2)=(I(\chi_1,\chi_2), I(\mu_1,\mu_2))$ with (without loss of generality) $\chi_1\mu_1,\chi_2\mu_1$ unramified, and the other two cross products of characters ramified. In this case, $L(\pi_1\times\pi_2,s)^{-1}$ has degree $2$ as a polynomial in $q^{-s}$.
\end{enumerate}

We now show how to obtain arithmetic reverse inclusions for cases $(1)$ and $(2)$ appearing above. As usual, by unramified twisting, we may assume that $\omega_1(\varpi)=\omega_2(\varpi)=1$. We start by noting that whenever $\omega:=\omega_1\omega_2$ is ramified, the key \Cref{lem: Kim} is no longer available to us. As such, we need another way to construct a second element in $I_A^\mathrm{new}(\pi_1,\pi_2)$ and then relate it to $L(\pi_1\times\pi_2,s)^{-1}\in I_A^\mathrm{new}(\pi_1,\pi_2)$. However, in all three remaining cases above, the $L$-factor arises from a \textit{single} regularized integral $\mathcal{I}_{\pi_1\times\pi_2}^\mathrm{new}(\gamma;s)$. This gives us enough control and allows us to obtain a semi-explicit second element in $I_A^\mathrm{new}(\pi_1,\pi_2)$ using ideas from \cite[\S $3$ \& \S $4$]{GroutidesRepresent.Theory}.

Let $\mathcal{S}_0(F^2,A)$ denote the $G$-stable subspace of Schwartz functions vanishing at $(0,0)$. For $(\phi,g_1,g_2)\in \mathcal{S}_0(F^2,A)\times G\times G$ a $(\pi_1\times\pi_2)$-integral datum, the results of \cite[\S $3$]{GroutidesRepresent.Theory} give 
\begin{align}\label{eq: compatc reduction formula}
Z(\phi,g_1W_{\pi_1}^\mathrm{new},g_2W_{\pi_2}^\mathrm{new};s)=\sum_\gamma n_\gamma V_\gamma q^{-m_\gamma s} I_{\pi_1\times\pi_2}^\mathrm{new}(\gamma;s)
\end{align}
where $\gamma=(\gamma_1,\gamma_2)$ runs over a finite subset of $P_\mathrm{diag}\backslash (G\times G)/(K_{c(\pi_1)}\times K_{c(\pi_2)})$, $n_\gamma\in A$, $m_\gamma\in \mathbf{Z}$, and $V_\gamma$ is a certain inverse volume factor with respect to a normalized Haar measure on $P$. Notice that, unlike \eqref{eq: reduction formula}, there is no factor of $(1-q^{-2s})$ on the left-hand side of \eqref{eq: compatc reduction formula}, for $\phi\in\mathcal{S}_0(F^2,A)$. This follows from the results of \cite[\S $3.1$]{GroutidesRepresent.Theory}, in particular \cite[Proposition $3.1.4$]{GroutidesRepresent.Theory}, \cite[Proposition $3.1.1$]{GroutidesRepresent.Theory} and its proof, and the  fact that the map ``$\Xi$'' of \textit{op. cit.} already takes values in the compact induction $$\left(\mathrm{c}\text{-}\mathrm{Ind}_{P_\mathrm{diag}}^{G\times G}\mathbf{1}\right)^{K_{c(\pi_1)}\times K_{c(\pi_2)}}$$
       for $\phi\in \mathcal{S}_0(F^2)$. We will now reverse engineer \eqref{eq: compatc reduction formula} and construct a datum $(\phi,g_1,g_2)\in \mathcal{S}_0(F^2,A)\times G\times G$ for which the sum on the right-hand side of \eqref{eq: compatc reduction formula} runs over a singleton set and has specific poles.

We start by recalling the following frequently used expression from \cite[\S $4$]{GroutidesRepresent.Theory}. For $\gamma=(g_{t,k_1,v_1},g_{0,k_2,v_2})\in G\times G$, we have  
\begin{align}\label{eq: 29}
  \mathcal{I}_{\pi_1\times\pi_2}^\mathrm{new}(\gamma;s)=\sum_{i\geq -k_2-c(\pi_2)}&q^{i(1-s)}\int_{\mathcal{O}^\times} \omega(y)\psi(-y\varpi^i)\\
   \nonumber &\times W_{\pi_1}^\mathrm{new}(g_{i+t,k_1,v_1y^{-1}})W_{\pi_2}^\mathrm{new}(g_{i,k_2,v_2y^{-1}})\ d^\times y.
\end{align}
Moreover, for every pair $(\pi_1,\pi_2)$ appearing in \eqref{eq: item 1}, \eqref{eq: item 2} (and \eqref{eq: item 3}), there exists a unique tuple $\mathbf{k}:=(\mathbf{k}_1,\mathbf{k}_2)\in \{0,\dots,c(\pi_1)\}\times \{0,\dots,c(\pi_2)\}$ for which \eqref{eq: 29} has a pole (necessarily exactly one pole in cases \eqref{eq: item 1} and \eqref{eq: item 2}). Moreover, every such pair is so-called ``non-boundary'' in the terminology of \cite[\S $4$]{GroutidesRepresent.Theory}. This implies that the associated inverse volume factor $V_\gamma\in (q-1)\mathbf{Z}.$ Combining this with the analysis of \eqref{eq: 29} carried out in \textit{op. cit.}, together with \cite[Lemma $3.3$, Lemma $3.4$ \& Lemma $3.6$]{Assing_2018}, we deduce the following. Fix $t=0$, $v_i=1$ and set $\gamma_\mathbf{k}:=(\gamma_{\mathbf{k},1},\gamma_{\mathbf{k},2}):=(g_{0,\mathbf{k}_1,1},g_{0,\mathbf{k}_2,1})$. If $(\pi_1,\pi_2)$ is a pair appearing in \eqref{eq: item 1} or \eqref{eq: item 2}, then
\begin{align}\label{eq: 1 and 2}
V_{\gamma_\mathbf{k}}\mathcal{I}_{\pi_1\times\pi_2}^\mathrm{new}(\gamma_\mathbf{k};s)=a(q^s)+u(\lambda-1) L(\pi_1\times\pi_2,s)
\end{align}
where $\lambda\in \{q,q^2\}$ is as in \eqref{eq: constant lambda}, $u\in A^\times$ and $a(q^s)\in A[q^s,q^{-s}]$. 
\begin{rem}\label{rem: non unit}
    If $(\pi_1,\pi_2)$ instead appears in \eqref{eq: item 3}, then the unit $u\in A^\times$ must be replaced by a certain Laurent polynomial $b(q^s)\in A[q^s,q^{-s}]$.
\end{rem}
\begin{lem}\label{lem: lemma cell datum} Fix notation as above and define the following data:
\begin{enumerate}
    \item The open compact subgroup $U_\mathbf{k}:= K_{c(\pi_1)}^{\gamma_{\mathbf{k},1}}\cap K_{c(\pi_2)}^{\gamma_{\mathbf{k},2}}\subseteq G.$
    \item The Schwartz function $\phi_\mathbf{k}:=\vol_G(U_\mathbf{k})^{-1}\cdot \mathbf{1}_{(0,1)\cdot U_\mathbf{k}}\in \mathcal{S}_0(F^2,A)$.
\end{enumerate}
    Then, the datum $(\phi_\mathbf{k},\gamma_{\mathbf{k},1},\gamma_{\mathbf{k},2})\in \mathcal{S}_0(F^2,A)\times G \times G$ is $(\pi_1\times\pi_2)$-integral and 
    \begin{align}
        \Phi(\phi_\mathbf{k}, \gamma_{\mathbf{k},1}W_{\pi_1}^\mathrm{new},\gamma_{\mathbf{k},2}W_{\pi_2}^\mathrm{new};q^s)=a(q^s)L(\pi_1\times\pi_2,s)^{-1}+u(\lambda-1).
    \end{align}
    \begin{proof}
       The datum is $(\pi_1\times\pi_2)$-integral by construction. By \eqref{eq: 1 and 2}, it suffices to show that $Z(\phi_\mathbf{k}, \gamma_{\mathbf{k},1}W_{\pi_1}^\mathrm{new},\gamma_{\mathbf{k},2}W_{\pi_2}^\mathrm{new};s)=V_{\gamma_\mathbf{k}}\mathcal{I}_{\pi_1\times\pi_2}^\mathrm{new}(\gamma_\mathbf{k};s)$, where $V_{\gamma_\mathbf{k}}:=\vol_{P}(P\cap U_\mathbf{k})^{-1}$ with $\vol_P$ the unramified left Haar measure on $P$. Since $\phi_\mathbf{k}$ vanishes at $(0,0)$, \cite[Proposition $3.1.1$ \& Proposition $3.1.4$]{GroutidesRepresent.Theory} reduce this to showing that $$\Xi\left(\phi_\mathbf{k}\otimes \mathbf{1}_{\gamma_\mathbf{k}\left(K_{c(\pi_1)}\times K_{c(\pi_2)}\right)}\right)=\mathbf{1}_{P\gamma_k\left(K_{c(\pi_1)}\times K_{c(\pi_2)}\right)}$$
       as elements of $C_c^\infty\left(P_\mathrm{diag}\backslash (G\times G)/\left(K_{c(\pi_1)}\times K_{c(\pi_2)}\right)\right)$, where $\Xi$ is the integral transform defined at the beginning of \cite[\S $3.1$]{GroutidesRepresent.Theory}. Indeed, writing $dg$ for the unramified Haar measure on $G$, we have 
       \begin{align}\label{eq: 30}
          \nonumber \Xi\left(\phi_\mathbf{k}\otimes \mathbf{1}_{\gamma_\mathbf{k}\left(K_{c(\pi_1)}\times K_{c(\pi_2)}\right)}\right)&(g_1,g_2)\\
&=\int_G\mathbf{1}_{\gamma_\mathbf{k}\left(K_{c(\pi_1)}\times K_{c(\pi_2)}\right)}(g^{-1}g_1,g^{-1}g_2) \phi_\mathbf{k}((0,1)g)\ dg\\
    \nonumber       &=\vol_G(U_\mathbf{k})^{-1}\int_{P\cdot U_\mathbf{k}}\mathbf{1}_{\gamma_\mathbf{k}\left(K_{c(\pi_1)}\times K_{c(\pi_2)}\right)}(g^{-1}g_1,g^{-1}g_2)\ dg
       \end{align}
       where the first equality follows from the definition in \textit{loc. cit.} and the second equality follows from the fact that $(0,1)g\in (0,1)U_\mathbf{k}$ if and only if $g\in P\cdot U_\mathbf{k}$. Hence \eqref{eq: 30} is non-zero only if $(g_1,g_2)\in P\cdot U_\mathbf{k}\gamma_\mathbf{k}(K_{c(\pi_1)}\times K_{c(\pi_2)})=P\gamma_\mathbf{k}(K_{c(\pi_1)}\times K_{c(\pi_2)})$. Since $\Xi\left(\phi_\mathbf{k}\otimes \mathbf{1}_{\gamma_\mathbf{k}\left(K_{c(\pi_1)}\times K_{c(\pi_2)}\right)}\right)$ is left $P$-invariant and right $(K_{c(\pi_1)}\times K_{c(\pi_2)})$-invariant by construction, it only remains to show that it takes the value $1$ on $\gamma_\mathbf{k}.$ Evaluating \eqref{eq: 30} at $\gamma_k$ easily gives the result.
    \end{proof}
\end{lem}
\begin{prop}
    Let $(\pi_1,\pi_2)$ be a pair of type \emph{\textbf{(P)}}, which appears in \eqref{eq: item 1} or \eqref{eq: item 2}. Then, 
$$(\lambda-1)\in I_A^\mathrm{new}(\pi_1,\pi_2)$$
where the constant $\lambda\in \{q,q^2\}$ is as in \eqref{eq: constant lambda}.
\begin{proof}
    By \Cref{prop: fr} and \Cref{lem: lemma cell datum} we have 
    \begin{align}
       \label{eq: one element} L(\pi_1\times\pi_2,s)^{-1}&\in I_A^\mathrm{new}(\pi_1,\pi_2)\\
       \label{eq: two elements} a(q^s)L(\pi_1\times\pi_2,s)^{-1}+u(\lambda-1)&\in I_A^\mathrm{new}(\pi_1,\pi_2)
    \end{align}
    where $a(q^s)\in A[q^s,q^{-s}]$ and $u\in A^\times$.
    Multiplying \eqref{eq: one element} by $a(q^s)$ and subtracting, we get $u(\lambda-1)\in I_A^\mathrm{new}(\pi_1,\pi_2)$. Since $u\in A^\times$, the result follows.
\end{proof}
\end{prop}

The last remaining case in our local analysis involves the type \textbf{(PP)} pairs which appear in \eqref{eq: item 3}. Explicitly, and without loss of generality, these are type \textbf{(PP)} pairs $(\pi_1,\pi_2)=(I(\chi_1,\chi_2),I(\mu_1,\mu_2))$ where $\chi_1\mu_1,\chi_2\mu_1$ are unramified and $\chi_1\mu_2,\chi_2\mu_2$ are ramified.

\begin{prop}
    Let $(\pi_1,\pi_2)$ be a type \emph{\textbf{(PP)}} pair that appears in \eqref{eq: item 3} as above. If we write $a_i:=(\chi_i\mu_1)(\varpi)$, then
\begin{align}\label{eq: last inclusion}(q-1)(qa_1-a_2)(qa_2-a_1)\in I_A^\mathrm{new}(\pi_1,\pi_2).\end{align}
\begin{proof}
    In this case, as mentioned in \Cref{rem: non unit}, \eqref{eq: 1 and 2} needs to be modified. As usual, we may prove this up to unramified twists, since once again the validity of the inclusion \eqref{eq: last inclusion} is unaffected. Thus, we may assume that $\omega_i(\varpi)=1.$ We use the same argument leading up to \eqref{eq: 1 and 2}, utilizing \cite[Lemmas $3.4,3.5,3.6$]{Assing_2018} and \cite[\S $4$]{GroutidesRepresent.Theory}. This gives 
    \begin{align*}
V_{\gamma_\mathbf{k}}\mathcal{I}_{\pi_1\times\pi_2}^\mathrm{new}(\gamma_\mathbf{k};s)=a(q^s)+u(q-1)q^{ms}b(q^s)L(\pi_1\times\pi_2,s),
    \end{align*}
    with $a(q^s)\in A[q^s,q^{-s}], u\in A^\times, m\in \mathbf{Z},$ and $
b(q^s):=(q-1)- (\chi_1(\varpi)^2+\chi_2(\varpi^2))+(a_1+a_2)q^{-s}$. By \Cref{lem: lemma cell datum} we deduce that \begin{align} a(q^s)L(\pi_1\times\pi_2,s)^{-1}+u(q-1)q^{ms}b(q^s)\in I_A^\mathrm{new}(\pi_1,\pi_2).\end{align} 
Since $L(\pi_1\times\pi_2,s)^{-1}\in I_A^\mathrm{new}(\pi_1,\pi_2)$ by \Cref{prop: fr}, and $uq^{ms}\in A[q^s,q^{-s}]^\times$, we deduce that $(q-1)b(q^s)\in I_A^\mathrm{new}(\pi_1,\pi_2).$ Computing the resultant of $b(q^s)$ and $L(\pi_1\times\pi_2,s)^{-1}$ tells us that $(qa_1-a_2)(qa_2-a_1)$ lies in the $A[q^s,q^{-s}]$-linear span of $b(q^s)$ and $L(\pi_1\times\pi_2,s)^{-1}$. Since $(q-1)b(q^s)\in I_A^\mathrm{new}(\pi_1,\pi_2)$, the result follows at once.
\end{proof}
\end{prop}

\section{The local result}\label{sec: main local result}
We can now combine the results of the previous two sections and state our main local result. Recall the abbreviations given to various types of pairs at the beginning of \Cref{sec: non existence}. For pairs of type \textbf{(rS)} and \textbf{(P)} it will be convenient to define the following constant. Writing $L(\pi_1\times\pi_2,s)^{-1}=\prod_{i=1}^d(1-a_iq^{-s})$ with $d\in \{1,2,4\}$, we define 
\begin{align}\label{eq: constant delta}\Delta(\pi_1,\pi_2):=\begin{dcases}
(\lambda-1),\ &\mathrm{if}\ d\in\{1\},\\
(\lambda-1)\prod_{\substack{1\leq i,j\leq d \\ i\neq j}}(\lambda a_i-a_j),\ &\mathrm{if}\ d\in\{2,4\},
\end{dcases}\end{align}
where $\lambda\in\{q,q^2\}$ is defined as in \eqref{eq: constant lambda}. Notice that in all cases $\Delta(\pi_1,\pi_2)\neq 0$.

\begin{thm}\label{thm: main local result}Let $\pi_1,\pi_2$ be smooth irreducible generic tempered representations of $G$. If $\ell=2$, also assume that $\pi_i$ is dihedral if it's supercuspidal. Let the algebra $A=A_{\pi_1,\pi_2}$ be as in \emph{\Cref{def: integrality}} and write $C_{\pi_1,\pi_2}(q^{-s})=L^\mathrm{imp}(\pi_1\times\pi_2,s)L(\pi_1\times\pi_2,s)^{-1}\in A[q^s,q^{-s}].$
    \begin{enumerate}
        \item  If $L(\pi_1\times\pi_2,s)=L^\mathrm{imp}(\pi_1\times\pi_2,s),$ i.e. the pair $(\pi_1,\pi_2)$ is in Table \ref{table: 2} or $c(\pi_1)=c(\pi_2)=0$,
        $$I_A^\mathrm{new}(\pi_1,\pi_2)=A[q^s,q^{-s}].$$
        \item If $(\pi_1,\pi_2)$ is in Table \ref{table: 3} and is of type \emph{\textbf{(C)}}, and $\eta$ is the non-trivial unramified quadratic character of $F^\times$, 
        $$I_A^\mathrm{new}(\pi_1,\pi_2)=\left\langle q^{t_{\pi_i}}-1,C_{\pi_1,\pi_2}(q^{-s})\right\rangle_{A[q^s,q^{-s}]}$$
        where the constant $t_{\pi_i}$ is $1$ if $\pi_i\not\simeq\eta\pi_i$ and $2$ if $\pi_i\simeq\eta\pi_i$.
        \item If $(\pi_1,\pi_2)$ is in Table \ref{table: 3} and is of type \emph{\textbf{(H)}} or type \emph{\textbf{(uS)}}, 
        $$I_A^\mathrm{new}(\pi_1,\pi_2)=\left\langle q-1,C_{\pi_1,\pi_2}(q^{-s}) \right\rangle_{A[q^s,q^{-s}]}.$$
        \item If $(\pi_1,\pi_2)$ is in Table \ref{table: 3} and is of type \emph{\textbf{(rS)}} or type \emph{\textbf{(P)}}, 
        \begin{align*}I_A^\mathrm{new}(\pi_1,\pi_2)\subseteq \left\langle q-1,C_{\pi_1,\pi_2}(q^{-s}) \right\rangle_{A[q^s,q^{-s}]}.\end{align*}
        If $\omega_1\omega_2$ is ramified,
        \begin{align*}\left\langle \Delta(\pi_1,\pi_2), L(\pi_1\times\pi_2,s)^{-1}\right\rangle_{A[q^s,q^{-s}]}\subseteq I_A^\mathrm{new}(\pi_1,\pi_2),\end{align*}
        and if $\omega_1\omega_2$ is unramified, 
         \begin{align*}\left\langle (q-1)\Delta(\pi_1,\pi_2), L(\pi_1\times\pi_2,s)^{-1}\right\rangle_{A[q^s,q^{-s}]}\subseteq I_A^\mathrm{new}(\pi_1,\pi_2).\end{align*}
    \end{enumerate}
\begin{proof}
    The proof is a combination of the results from \Cref{sec: existence} and \Cref{sec: non existence}.
\end{proof}
\end{thm}
\section{Rankin-Selberg Euler systems}\label{sec: Euler systems}
\subsection{Setup}\label{sec:setup}
Let $f_1,f_2$ be normalized cuspidal newforms of weights $k_1+2,k_2+2$ greater than or equal to $2$, levels $\Gamma_1(N_1),\Gamma_1(N_2)$ with $N_i\geq 5$, and characters $\omega_1,\omega_2.$ Let $E=E_{f_1,f_2}$ be a large enough number field as in \cite[Definition $5.2.1$]{GroutidesRepresent.Theory}. It needs to be large enough to contain the Galois closure of $\mathbf{Q}(f_1,f_2)$ and certain roots of unity determined by $f_1,f_2$ (in particular it contains $\ell^{1/2}$ for all $\ell\mid N_1N_2)$. We assume that $f_1,f_2$ are \textit{ordinary} at an odd prime $p\geq 5$ coprime to $N_1N_2=:N$, or more precisely at a prime $\mathfrak{P}$ of $E$ above $p$. We write $\mathcal{O}_{\mathfrak{P}}$ for the ring of integers of $E_{\mathfrak{P}}$, $\varpi_\mathfrak{P}$ for a choice of uniformizer, and $v_\mathfrak{P}$ for the  valuation normalized by $v_\mathfrak{P}(\varpi_\mathfrak{P})=1$. We once and for all fix an isomorphism $\overline{\mathbf{Q}}_p\simeq \mathbf{C}$ extending the embedding $E\hookrightarrow \overline{\mathbf{Q}}_p$ determined by $\mathfrak{P}|p.$

We write $\varphi_{f_i}$ for the associated $\GL(2)$ automorphic form, due to Gelbart \cite{gelbart1975automorphic}. This generates an irreducible unitary cuspidal automorphic representation $\pi_{f_i}\simeq \pi_{f_i,\infty} \otimes (\otimes'_{\ell} \pi_{f_i,\ell})$ which is everywhere locally (and globally) generic, and tempered. Additionally, due to Deligne \cite{Deligne1971}, to each $f_i$ we can associate a $2$-dimensional $E_{\mathfrak{P}}$-linear  $G_\mathbf{Q}$-representation $V_{\mathfrak{P}}(f_i).$ For a prime $\ell$, we write $\mathrm{Frob}_\ell$ to denote arithmetic Frobenius at $\ell$, and $I_\ell$ to denote the inertia subgroup at $\ell$. 
\subsection{Primitive and imprimitive $L$-functions}\label{sec: L functions}
Classically, to the two newforms $f_1,f_2$ one can associate the following \textit{imprimitive} $L$-function in the form of the Dirichlet series
\begin{align}\label{eq: imprimitive L function}
    L^\mathrm{imp}(f_1\times f_2,s):= L_{(N)}(\omega_1\omega_2,2s-2-k_1-k_2)\sum_{n\geq 1}a_n(f_1)a_n(f_2)n^{-s},
\end{align}
where $L_{(N)}(\omega_1\omega_2,s)$ denotes the Dirichlet $L$-function of $\omega_1\omega_2$ with its Euler factors at primes dividing $N$ removed.
The imprimitive $L$-function admits an Euler product decomposition $L^\mathrm{imp}(f_1\times f_2,s)=\prod_\ell L_\ell^\mathrm{imp}(f_1\times f_2 ,s)=\prod_\ell P_{f_1,f_2,\ell}^\mathrm{imp}(\ell^{-s})^{-1}$.

By passing to the Galois side, the \textit{primitive} $L$-function is defined via the Euler product
\begin{align}\label{eq: primitive L function Galois}
    L^\mathrm{prim}(f_1\times f_2,s)&:=\prod_\ell L_\ell^\mathrm{prim}(f_1\times f_2,s):=\prod_\ell P_{f_1,f_2,\ell}^\mathrm{prim}(\ell^{-s})^{-1}\\
 \nonumber P_{f_1,f_2,\ell}^\mathrm{prim}(X)&:=\begin{dcases}
        \det(1- X \mathrm{Frob}_\ell^{-1}\ |\ (V_{\mathfrak{P}}(f_1)\otimes V_{\mathfrak{P}}(f_2))^{I_\ell}),\ &\mathrm{if}\ \ell\neq p\\
        \det(1-X\varphi \ |\ (V_{\mathfrak{P}}(f_1)\otimes V_{\mathfrak{P}}(f_2) \otimes B_\mathrm{cris})^{G_{\mathbf{Q}_\ell}})\  &\mathrm{if}\ \ell=p,
    \end{dcases}
\end{align}
where $B_\mathrm{cris}$ denotes Fontaine's crystalline period ring \cite{fontainePeriods} and $\varphi$ denotes crystalline Frobenius. 

The $L$-function $L^\mathrm{imp}(f_1\times f_2,s)$ is called imprimitive because it only agrees with $L^\mathrm{prim}(f_1\times f_2,s)$ up to finitely many Euler factors. More specifically, if $\ell \nmid N$, then $L_\ell^\mathrm{imp}(f_1\times f_2,s)= L_\ell^\mathrm{prim}(f_1\times f_2,s)$. If $\ell\mid N$, however, this is not always the case. 
\begin{rem}
    It is not in general true that $L_\ell^\mathrm{imp}(f_1\times f_2,s)$ and $L_\ell^\mathrm{prim}(f_1\times f_2,s)$ differ for all primes $\ell\mid N$. What is always true is that $P_{f_1,f_2,\ell}^\mathrm{imp}(X)$ divides $P_{f_1,f_2,\ell}^\mathrm{prim}(X)$ as polynomials in $\mathcal{O}_{\mathfrak{P}}[X]$. Moreover, if $\ell\nmid N$, then 
    $$P_{f_1,f_2,\ell}(X):=P_{f_1,f_2,\ell}^\mathrm{imp}(X)=P_{f_1,f_2,\ell}^\mathrm{prim}(X).$$
\end{rem}

There is a third way to define an $L$-function associated with $f_1,f_2$, that is, via an Euler product of $L$-factors associated to local components of the $\pi_{f_i}$. More specifically, we define 
\begin{align}
    L(\pi_{f_1}\times\pi_{f_2},s):=\prod_\ell L(\pi_{f_1,\ell}\times \pi_{f_2,\ell},s)
\end{align}
where each local $L$-factor $L(\pi_{f_1,\ell}\times \pi_{f_2,\ell},s)$ is defined via \Cref{thm: jacquet zeta integral} as a GCD of a family of local zeta integrals.

\begin{defn}
    We define the set of bad primes of $f_1,f_2$ as 
    $$S_{f_1,f_2}^\mathrm{bad}:=\{\ell\ \mathrm{prime}\ |\ L_\ell^\mathrm{imp}(f_1\times f_2,s)\neq L_\ell^\mathrm{prim}(f_1\times f_2,s) \}\subseteq \{\ell \ \mathrm{prime}\ |\ \ell \ \mathrm{divides}\ N\}.$$
\end{defn}
Let $$\kappa:=\frac{k_1+k_2+2}{2}.$$ We have the following comparison identities between the different types of Euler factors,
\begin{align}
    L^\mathrm{imp}_\ell(f_1\times f_2,s)=\begin{dcases}
        L(\pi_{f_1,\ell}\times \pi_{f_2,\ell},s-\kappa),\ &\mathrm{if}\ \ell\not\in S_{f_1,f_2}^\mathrm{bad},\\
        L^\mathrm{imp}(\pi_{f_1,\ell}\times \pi_{f_2,\ell},s-\kappa),\ &\mathrm{if}\ \ell\in S_{f_1,f_2}^\mathrm{bad},
    \end{dcases}
    \end{align}
    where $L^\mathrm{imp}(\pi_{f_1,\ell}\times \pi_{f_2,\ell},s)$ is as in \Cref{def: imprimitv L factor}, and
    \begin{align}
    L_\ell^\mathrm{prim}(f_1\times f_2,s)&=L(\pi_{f_1,\ell}\times \pi_{f_2,\ell},s-\kappa)
\end{align}
for all $\ell$.
\begin{defn}
    For $\ell\in S_{f_1,f_2}^\mathrm{bad}$, we set 
    $$C_{f_1,f_2,\ell}(X):=\frac{P_{f_1,f_2,\ell}^\mathrm{prim}(X)}{P_{f_1,f_2,\ell}^\mathrm{imp}(X)}\in \mathcal{O}_{\mathfrak{P}}[X].$$
\end{defn}
With this notation, we have 
\begin{align*}L^\mathrm{imp}(f_1\times f_2,s)&=\left(\prod_{\ell\in S_{f_1,f_2}^\mathrm{bad}} C_{f_1,f_2,\ell}(\ell^{-s}) \right) L^\mathrm{prim}(f_1\times f_2,s)\\
L^\mathrm{imp}(f_1\times f_2,s)&=\left(\prod_{\ell\in S_{f_1,f_2}^\mathrm{bad}} C_{f_1,f_2,\ell}(\ell^{-s}) \right) L(\pi_{f_1}\times \pi_{f_2},s-\kappa).
\end{align*}
\subsection{Euler systems}
 The four-dimensional Galois representation $(V_{\mathfrak{P}}(f_1)\otimes V_{\mathfrak{P}}(f_2))^*$ naturally appears in the degree-two absolute \'etale cohomology of the product of modular curves $Y_1(N)^2:=Y_1(N)\times Y_1(N)$, where we recall that $N=N_1N_2$. More specifically, by work of Kings-Loeffler-Zerbes \cite{KLZ15}, there exists a projection map
\begin{align}\label{eq: proj map}
    H^2_{\mathrm{\acute{e}t}}(Y_1(N)_{\overline{\mathbf{Q}}}^2, \mathrm{TSym}^{[k_1,k_2]}\mathscr{H}_{E_{\mathfrak{P}}}(2))\rightarrow (V_{\mathfrak{P}}(f_1)\otimes V_{\mathfrak{P}}(f_2))^*=:V,
\end{align}
where $\mathrm{TSym}^{[k_1,k_2]}\mathscr{H}_{E_{\mathfrak{P}}}= \mathrm{TSym}^{k_1}\mathscr{H}_{E_{\mathfrak{P}}}\boxtimes \mathrm{TSym}^{k_2}\mathscr{H}_{E_{\mathfrak{P}}}$, and $\mathrm{TSym}^{k_i}\mathscr{H}_{E_{\mathfrak{P}}}$ denotes the degree-$k_i$ symmetric tensors of the \'etale sheaf associated to the first homology of the universal elliptic curve over $Y_1(N)$. For more details regarding this construction we refer the reader to \cite{KLZ15}. The above projection map gives rise to a natural Galois-stable $\mathcal{O}_{\mathfrak{P}}$-lattice in $V$.
\begin{defn}\label{def: integral lattice}
   Define $T$ to be the image of the $\mathcal{O}_{\mathfrak{P}}$-integral cohomology group $H^2_{\mathrm{\acute{e}t}}(Y_1(N)_{\overline{\mathbf{Q}}}^2, \mathrm{TSym}^{[k_1,k_2]}\mathscr{H}_{\mathcal{O}_{\mathfrak{P}}}(2))$ under \eqref{eq: proj map}. 
\end{defn}
Given an integer $n\geq 1,$ we write $\mathbf{Q}(\mu_n)$ for the $n$-th cyclotomic field. We write
$$H^1_\mathrm{Iw}(\mathbf{Q}(\mu_{mp^\infty}),T):=\varprojlim_{i}H^1(\mathbf{Q}(\mu_{mp^i}),T)$$
where the transition maps are given with respect to Galois corestriction.
\begin{defn}
    Let $c>0$ be an integer coprime to $6pN$. The construction of \cite{KLZreclaw} gives rise to a family of Iwasawa cohomology classes (``imprimitive Beilinson-Flach elements''), ranging over square-free integers $m$ coprime to $cpN$,
    $$_c\mathrm{BF}^\mathrm{imp}_{f_1,f_2,m}\in H^1_\mathrm{Iw}(\mathbf{Q}(\mu_{mp^\infty}),T)$$
    satisfying the Euler system norm relation
    \begin{align}\label{eq: ES norm relations}\mathrm{cores}^{m\ell}_m( _c\mathrm{BF}^\mathrm{imp}_{f_1,f_2,m\ell})=P_{f_1,f_2,\ell}(\ell^{-1}\sigma_\ell^{-1})\cdot\ _c\mathrm{BF}^\mathrm{imp}_{f_1,f_2,m},\end{align}
    where $\sigma_\ell$ denotes arithmetic Frobenius at $\ell$ as an element of $\mathrm{Gal}(\mathbf{Q}(\mu_{mp^\infty})/\mathbf{Q}).$
\end{defn}
\subsubsection{Relation to imprimitive $p$-adic $L$-function}\label{sec: impr p adic L function}
We call these classes imprimitive, since the bottom class $_c\mathrm{BF}^\mathrm{imp}_{f_1,f_2,1}$ is related to the \textit{imprimitive} Hida-Panchishkin Rankin-Selberg $p$-adic $L$-function $\mathcal{L}_p^\mathrm{imp}(f_1,f_2)$ (\textit{cf}. \cite[Theorem $2.7.4$]{KLZreclaw}). Indeed, assume that $f_1,f_2$ are non-Eisenstein modulo $\mathfrak{P}$, and $p$-distinguished. Also assume the no-exceptional-zero hypothesis of \cite[\S $11.1.4$ (Hyp(NEZ))]{KLZreclaw}, which is automatically satisfied when $k_1\neq k_2$. Let $\mathrm{Col}=\mathrm{Col}^{(f_1,\xi)}$ denote the integral Coleman map from \cite[Definition $11.6.3$]{KLZreclaw} determined by a choice of $\mathcal{O}_\mathfrak{P}$-basis $\xi$ of the free rank-one module $\mathrm{Hom}_{\mathcal{O}_\mathfrak{P}}(\mathscr{F}^{-+}T,\mathcal{O}_\mathfrak{P})$. Then, as elements of the Iwasawa algebra $\mathcal{O}_\mathfrak{P}[[\mathrm{Gal}(\mathbf{Q}(\mu_{p^\infty})/\mathbf{Q})]]$, the explicit reciprocity law of \cite{KLZreclaw} gives
\begin{align}
    \mathrm{Col}( _c\mathrm{BF}^\mathrm{imp}_{f_1,f_2,1})=(c^2-c^{2\mathbf{j}-k_1-k_2}\omega_1(c)^{-1}\omega_2(c)^{-1})\frac{\mathcal{L}_p^\mathrm{imp}(f_1,f_2,1+\mathbf{j})}{\Omega},
\end{align}
where $\Omega\in E_\mathfrak{P}^\times$ is a certain period determined by $\xi$, and $\mathbf{j}:\mathrm{Gal}(\mathbf{Q}(\mu_{p^\infty})/\mathbf{Q})\rightarrow \mathcal{O}_\mathfrak{P}[[\mathrm{Gal}(\mathbf{Q}(\mu_{p^\infty})/\mathbf{Q})]]$ is the canonical character.

Using an argument of Loeffler-Zerbes \cite{loeffler2025euleradjointmodularform}, we may refine these classes, after giving away some uniform power of $\varpi_\mathfrak{P}$, to an Euler system with optimal (i.e. primitive) local Euler factors at \textit{all} primes. This $\varpi_\mathfrak{P}$-power is, a priori, abstractly defined. Our main theorem of this section is an explicit lower and upper bound for this uniform power of $\varpi_\mathfrak{P}$, depending on the local components of $f_1,f_2$ at primes in $S_{f_1,f_2}^\mathrm{bad}$. But first, we recall how these denominators arise.

\subsubsection{Primitive Rankin-Selberg Euler systems and uniform denominators}\label{sec: denominators} Let $S$ denote the finite set of primes consisting of the prime divisors of $N$ and let $c>0$ be an integer coprime to $6pN$. In particular, $S\supseteq S_{f_1,f_2}^\mathrm{bad}$. Let $\mathcal{R}$ denote the set of square-free positive integers that are coprime to $cpN$. Let $\mathcal{W}_E(\pi_{f_i,\ell})$ be the corresponding $E$-rational Whittaker model of $\pi_{f_i,\ell}.$ Consider the space of local input data at $S$, $\mathcal{D}_S:=\otimes_{\ell\in S} \mathcal{D}_\ell$ where 
$\mathcal{D}_\ell:= \mathcal{S}(\mathbf{Q}_\ell^2,E )\otimes_E \mathcal{W}_E(\pi_{f_1,\ell})\otimes_E \mathcal{W}_E(\pi_{f_2,\ell}).$
As recalled in the proof of \cite[Proposition $3.4.1$]{loeffler2025euleradjointmodularform}, for any choice of input data $\delta_S\in \mathcal{D}_S$, one can construct a family of Iwasawa cohomology classes $_cz_m(\delta_S), m\in\mathcal{R}$. By construction, the classes $_c\mathrm{BF}_{f_1,f_2,m}^\mathrm{imp}$ are constructed in this way from the data $\delta_S^\mathrm{imp}:=\otimes_{\ell \in S}(\phi_{\tau_\ell}\otimes W_{\pi_{f_1,\ell}}^\mathrm{new}\otimes W_{\pi_{f_2,\ell}}^\mathrm{new})$ with $\phi_{\tau_\ell}$ as in \eqref{eq: Schwartz function}, after using Rubin's \cite[Lemma IX.$6.1$]{rubin2000annals} to obtain the correct norm-compatibility at each $m\in \mathcal{R}$ (\textit{cf.} \cite[Proposition $3.3.4$]{loeffler2025euleradjointmodularform}). One may repeat this process with any choice of $\delta_S\in \mathcal{D}_S$, and in particular with $\delta_S^\mathrm{prim}=\otimes_{\ell\in S}\delta_\ell^\mathrm{prim}$ with each $\delta_\ell^\mathrm{prim}\in\mathcal
D_\ell$ an exact Rankin-Selberg test vector, i.e. $Z(\delta_\ell^\mathrm{prim};s)=L(\pi_{f_1,\ell}\times\pi_{f_2,\ell},s)$. The resulting classes constructed from $\delta_S^\mathrm{prim}$ will satisfy the same Euler system norm relations \eqref{eq: ES norm relations}, they will have the correct local factors at primes $\ell\in S$, and they will have denominators uniformly bounded in $m$ (only depending on $\delta_S^\mathrm{prim}$). 

These denominators arise as follows:
\begin{enumerate}
    \item We first write $\delta_\ell^\mathrm{prim}$ as a finite sum $\sum_{i\in I_\ell}\phi_\ell^{(i)}\otimes g_{1,\ell}^{(i)}W_{\pi_{f_1,\ell}}^\mathrm{new}\otimes g_{2,\ell}^{(i)}W_{\pi_{f_2,\ell}}^\mathrm{new}$.
    \item For $i\in I_\ell$, since $\phi_\ell^{(i)}$ is smooth and compactly supported, it takes finitely many values. Let  $m_{\phi_\ell^{(i)}}\in E$ be the value of $\phi_\ell^{(i)}$ with the smallest $p$-adic valuation.
    \item For $i\in I_\ell$, set 
\begin{align*}
t_\ell^{(i)}=\max \left\{v_\mathfrak{P}(J_{(\phi_\ell^{(i)},g_{1,\ell}^{(i)},g_{2,\ell}^{(i)})})-v_\mathfrak{P}(m_{\phi_\ell^{(i)}}),0\right\}\in\mathbf{Z}_{\geq 0},
\end{align*}
where $J_{(\phi_\ell,g_{1,\ell},g_{2,\ell})}\in \mathbf{Z}_{\geq 1}$ is as in \Cref{def: integrality}.
\item Set $t_\ell=\max_{i\in I_\ell} t_\ell^{(i)}$. There exists a minimal value of $t_\ell\in\mathbf{Z}_{\geq 0}$, in the above construction, out of all possible ways of expressing $\delta_\ell^\mathrm{prim}\in \mathcal{D}_\ell$ as a finite sum $\sum_{i\in I_\ell}\phi_\ell^{(i)}\otimes g_{1,\ell}^{(i)}W_{\pi_{f_1,\ell}}^\mathrm{new}\otimes g_{2,\ell}^{(i)}W_{\pi_{f_2,\ell}}^\mathrm{new}$. We denote this minimal value by $t(\delta_\ell^\mathrm{prim})\in \mathbf{Z}_{\geq 0}.$
\item By work of Loeffler-Skinner-Zerbes in \cite{loeffler2021euler} and \cite{Loeffler_2021}, the \textit{denominator} of the collection $_cz_m(\delta_S^\mathrm{prim})$ is $\varpi_\mathfrak{P}^{t(\delta_S^\mathrm{prim})}$ with $t(\delta_S^\mathrm{prim}):=\sum_{\ell\in S}t(\delta_\ell^\mathrm{prim})\in\mathbf{Z}_{\geq 0}$.
\end{enumerate}
Thus, the classes $_cz_m(\delta_S^\mathrm{prim}), m\in\mathcal{R},$ are integral (i.e. they descend to the cohomology of $T$) if no denominators are present (i.e. if $t(\delta_S^\mathrm{prim})=0$). In other words, the classes $_cz_m(\delta_S^\mathrm{prim}),m\in\mathcal{R},$ are integral if at each prime $\ell$ the local component $\delta_\ell^\mathrm{prim}$ comes from some finite linear combination of $(\pi_{f_1,\ell}\times\pi_{f_2,\ell})$-integral data. Otherwise, we need to kill off this power of $\varpi_\mathfrak{P}$.

Using this, the argument of Loeffler-Zerbes \cite[Proposition $3.4.1$]{loeffler2025euleradjointmodularform} gives rise to the following. 
\begin{prop}[Loeffler-Zerbes]\label{thm: LZ}
Let $\delta_S^\mathrm{prim}=\otimes_{\ell\in S}\delta_\ell^\mathrm{prim}$ be an exact Rankin-Selberg test vector \emph{(}i.e. for all $\ell\in S$ $Z(\delta_\ell^\mathrm{prim};s)=L(\pi_{f_1,\ell}\times\pi_{f_2,\ell},s)$\emph{)}. Then, there exists a family of classes (``primitive Beilinson-Flach elements'') $$\{ _c\mathrm{BF}_{f_1,f_2,m}^\mathrm{prim}=\ _c\mathrm{BF}_{f_1,f_2,m}^\mathrm{prim}(\delta_S^\mathrm{prim})\in H^1_\mathrm{Iw}(\mathbf{Q}(\mu_{mp^\infty}),T)\}_{m\in \mathcal{R}
    },$$
    obtained from $_cz_m(\delta_S^\mathrm{prim})$,
    which satisfy the Euler system norm relations \eqref{eq: ES norm relations}, such that 
   \begin{align}\label{eq: exponent}{\varpi_\mathfrak{P}^{t(\delta_S^\mathrm{prim})}}\cdot\ _c\mathrm{BF}_{f_1,f_2,1}^\mathrm{imp}=\left(\prod_{\ell\in S_{f_1,f_2}^\mathrm{bad}} C_{f_1,f_2,\ell}(\ell^{-1}\sigma_\ell^{-1}) \right)\cdot\   _c\mathrm{BF}_{f_1,f_2,1}^\mathrm{prim}.\end{align}
    \begin{proof}
        The proof follows in exactly the same way as the proof of \cite[Proposition $3.4.1$]{loeffler2025euleradjointmodularform}. The local multiplicity one result for reducible Whittaker-type representations is again supplied by (the totally split case of) \cite{loeffler2021gross}. The mentioned linear functional on $\mathcal{D}_S$ is given, in our case, by a product of local Rankin-Selberg zeta integrals $Z.$
        The only minor difference is that in the second part of the proof of \cite[Proposition $3.4.1$]{loeffler2025euleradjointmodularform}, one considers specializations at characters of the full $\mathrm{Gal}(\mathbf{Q}(\mu_{p^\infty})/\mathbf{Q})$ instead of the Galois group of the $\mathbf{Z}_p$-extension contained in $\mathbf{Q}(\mu_{p^\infty})$ denoted by $\Gamma^\mathrm{cy}$ in \cite{loeffler2025euleradjointmodularform}.
    \end{proof}
\end{prop}
\subsubsection{Relation to primitive $p$-adic $L$-function}
These classes are called primitive since the bottom class is related to the Euler-corrected primitive Rankin-Selberg $p$-adic $L$-function $\mathcal{L}_p^\mathrm{prim}$. Indeed, under the same hypotheses and notation of \Cref{sec: impr p adic L function}, the explicit reciprocity law of \cite{KLZreclaw} gives
\begin{align}
    \mathrm{Col}( _c\mathrm{BF}^\mathrm{prim}_{f_1,f_2,1})=(c^2-c^{2\mathbf{j}-k_1-k_2}\omega_1(c)^{-1}\omega_2(c)^{-1})\varpi_\mathfrak{P}^{t(\delta_S^\mathrm{prim})}\frac{\mathcal{L}_p^\mathrm{prim}(f_1,f_2,1+\mathbf{j})}{\Omega},
\end{align}
as elements of the Iwasawa algebra $\mathcal{O}_\mathfrak{P}[[\mathrm{Gal}(\mathbf{Q}(\mu_{p^\infty})/\mathbf{Q})]]$.

\subsubsection{Minimizing $t(\delta_{S}^\mathrm{prim})$}
Our main theorem of this section gives explicit bounds for the minimal possible value of the exponent $t(\delta_{S}^\mathrm{prim})\in \mathbf{Z}_{\geq 0}$, out of all possible choices of exact test vectors $\delta_\ell^\mathrm{prim}\in\mathcal{D}_\ell$ for all $\ell\in S$. 

\begin{defn}
    For each $\ell\in S$, we define $t_\ell^\mathrm{prim}\in\mathbf{Z}_{\geq 0}$ to be the minimal value of $t(\delta_\ell^\mathrm{prim})$ out of all possible choices of exact test vectors $\delta_\ell^\mathrm{prim}\in\mathcal{D}_\ell$. We set
    $$t_S^\mathrm{prim}:=\sum_{\ell\in S} t_\ell^\mathrm{prim}\in\mathbf{Z}_{\geq 0}.$$
\end{defn}

Since our main local result \Cref{thm: main local result} involves various cases depending on types of pairs, we define the following constants which depend on these cases. 
\begin{defn}\label{def: lower and upper bound}
    Let $\ell\in S_{f_1,f_2}^\mathrm{bad}$. We define the non-negative integer
    \begin{align*}
    t^{f_1,f_2}_\ell&:=\begin{dcases}
           \min\{v_\mathfrak{P}(\ell^{t_{\pi_{f_i,\ell}}}-1),v_\mathfrak{P}(C_{f_1,f_2,\ell}(\ell^{-\kappa}))\},\ &\mathrm{if}\ (\pi_{f_1,\ell},\pi_{f_2,\ell})\ \mathrm{is\ of\ type\ \emph{\textbf{(C)}}},\\
           \min\{v_\mathfrak{P}(\ell-1),v_\mathfrak{P}(C_{f_1,f_2,\ell}(\ell^{-\kappa}))\},\ &\mathrm{otherwise},
       \end{dcases}
    \end{align*}
    where $t_{\pi_{f_i,\ell}}\in\{1,2\}$ is defined as in \emph{\Cref{prop: supercuspidal}}. We also define the non-negative integer
    \begin{align*}
        T_\ell^{f_1,f_2}:=\begin{dcases}
            v_\mathfrak{P}(\ell^{t_{\pi_{f_i,\ell}}}-1),\ &\mathrm{if}\ (\pi_{f_1,\ell},\pi_{f_2,\ell})\ \mathrm{is\ of\ type\ \emph{\textbf{(C)}}},\\
            v_\mathfrak{P}(\ell-1),\ &\mathrm{if}\ (\pi_{f_1,\ell},\pi_{f_2,\ell})\ \mathrm{is\ of\ type\ \emph{\textbf{(H)}}\ or\ \emph{\textbf{(uS)}}},\\
            v_\mathfrak{P}(\Delta(\pi_{f_1,\ell},\pi_{f_2,\ell})),\ &\begin{aligned}&\mathrm{if}\ (\pi_{f_1,\ell},\pi_{f_2,\ell})\ \mathrm{is\ of\ type\ \emph{\textbf{(rS)}}\ or\ \emph{\textbf{(P)}}}\\
            &\mathrm{and\ }\omega_{1,\ell}\omega_{2,\ell}\ \mathrm{is\ ramified},\end{aligned}\\
            v_\mathfrak{P}((\ell-1)\Delta(\pi_{f_1,\ell},\pi_{f_2,\ell})),\ &\begin{aligned}&\mathrm{if}\ (\pi_{f_1,\ell},\pi_{f_2,\ell})\ \mathrm{is\ of\ type\ \emph{\textbf{(rS)}}\ or\ \emph{\textbf{(P)}}}\\
            &\mathrm{and\ }\omega_{1,\ell}\omega_{2,\ell}\ \mathrm{is\ unramified},\end{aligned}
        \end{dcases}
    \end{align*}
    where the constant $\Delta(\pi_{f_1,\ell},\pi_{f_2,\ell})\in \mathcal{O}_\mathfrak{P}\backslash\{0\}$ is defined as in \eqref{eq: constant delta}. Finally, we define 
    $$t^{f_1,f_2}:=\sum_{\ell\in S_{f_1,f_2}^\mathrm{bad}} t_\ell^{f_1,f_2},\ \ T^{f_1,f_2}:=\sum_{\ell\in S_{f_1,f_2}^\mathrm{bad}} T_\ell^{f_1,f_2}.$$
\end{defn}
\begin{thm}\label{thm: bounds}
    If $\ell\in S\backslash S_{f_1,f_2}^\mathrm{bad}$ we have $t_\ell^\mathrm{prim}=0$, and if $\ell\in S_{f_1,f_2}^\mathrm{bad}$ we have
    \begin{align}
        t_\ell^{f_1,f_2}\leq t_\ell^\mathrm{prim}\leq T_\ell^{f_1,f_2}.
    \end{align}
    Hence 
    \begin{align*}
        t^{f_1,f_2}\leq t_S^\mathrm{prim}\leq T^{f_1,f_2}.
    \end{align*}
    \begin{proof}
        For $\ell\in S$, let $\delta_\ell^\mathrm{prim}$ be a choice of exact test vector. Let $x\in\mathcal{O}_E$ be such that $v_\mathfrak{P}(x)=1$, i.e. $x\in\mathfrak{P}\backslash\mathfrak{P}^2$. By construction, $x^{t(\delta_\ell^\mathrm{prim})}\delta_\ell^\mathrm{prim}$ is a finite combination of $(\pi_{f_1,\ell}\times\pi_{f_2,\ell})$-integral data over the algebra $A_{\mathfrak{P}}:=E\cap \mathcal{O}_{\mathfrak{P}}\subseteq E$. Hence, 
        \begin{align*}
x^{t(\delta_\ell^\mathrm{prim})}=\Phi(x^{t(\delta_\ell^\mathrm{prim})}\delta_\ell^\mathrm{prim};\ell^{s}) \big |_{s=0}\in I_{A_{\mathfrak{P}}}^\mathrm{new}(\pi_{f_1,\ell},\pi_{f_2,\ell})\big |_{s=0}.
        \end{align*}
        The lower bound now follows from \Cref{thm: main local result} with $A=A_{\mathfrak{P}}$. For the upper bound, \Cref{thm: main local result} also tells us that $\delta_\ell^\mathrm{prim}$ can be taken to be of the form $x^{-T_\ell^{f_1,f_2}}\delta_\ell^\mathrm{int}$ where $\delta_\ell^\mathrm{int}$ is a finite combination of $(\pi_{f_1,\ell}\times\pi_{f_2,\ell})$-integral data over the algebra $A_{\mathfrak{P}}$. From this, the upper bound follows at once.
    \end{proof}
\end{thm}

\bibliography{citation} 
\bibliographystyle{amsalpha}
\address{Instituto Matemáticas de la Universidad de Sevilla, Seville 41012,
Spain}
\email{alexgroutides21@gmail.com}

\end{document}